\documentclass[12pt]{amsart}
\usepackage[T1]{fontenc}
\usepackage{lmodern}
\usepackage[letterpaper,margin=1in]{geometry}
\usepackage{preamble}

\begin{document}

\newcommand\restr[2]{{
  \left.\kern-\nulldelimiterspace 
  #1 
  \vphantom{\big|} 
  \right|_{#2} 
  }}

\makeatletter
\makeatother

\makeatletter
\newcommand{\colim@}[2]{%
  \vtop{\m@th\ialign{##\cr
    \hfil$#1\operator@font colim$\hfil\cr
    \noalign{\nointerlineskip\kern1.5\ex@}#2\cr
    \noalign{\nointerlineskip\kern-\ex@}\cr}}%
}
\newcommand{\colim}{%
  \mathop{\mathpalette\colim@{\rightarrowfill@\textstyle}}\nmlimits@
}
\makeatother

\newcommand\rightthreearrow{%
        \mathrel{\vcenter{\mathsurround0pt
                \ialign{##\crcr
                        \noalign{\nointerlineskip}$\rightarrow$\crcr
                        \noalign{\nointerlineskip}$\rightarrow$\crcr
                        \noalign{\nointerlineskip}$\rightarrow$\crcr
                }%
        }}%
}
\newcommand{\Einf}{{\mathbb{E}_\infty}}
\newcommand{\N}{\mathbb{N}}
\newcommand{\sline}{\mrm{sLine}}
\renewcommand{\sl}{\mrm{sl}}
\newcommand{\gl}{\mrm{gl}}
\newcommand{\bdd}{\Gamma^{\mrm{bdd}}}
\newcommand{\bsu}{\mrm{bsu}}
\newcommand{\bPic}{\mathbf{Pic}}
\newcommand{\mell}{\eu{M}_{\mrm{ell}}^\mrm{or}}
\newcommand{\MSpin}{\mrm{MSpin}}
\newcommand{\ksu}{\mrm{ksu}}
\newcommand{\kstr}[1]{{{#1}\text{-}\mrm{str}}}

\title{Structured Picard elements}         
\author{Langwen Hui and Kiran Luecke}        
\date{\today}          
\begin{abstract}
    We introduce the notion of an $n$-strict structure on Picard elements, interpolating between ordinary and strict Picard elements, and establish some general theory thereof, including a new invariant of $\Einf$-rings. We then present a wide range of applications, including disproofs of some conjectures of Hovey and Ravenel concerning the chromatic support of bordism spectra, the construction of a canonical $\Einf$-version of the topological Jacobi orientation, and partially strict structures on certain line bundles in equivariant elliptic cohomology.
\end{abstract}
\maketitle

\begingroup
\setlength{\parskip}{0pt}
\tableofcontents
\endgroup

\section{Introduction}

In classical algebraic geometry, a fundamental object attached to a scheme $X$ is its Picard group $\mrm{Pic}(X)$, whose underlying set consists of isomorphism classes of invertible modules over the structure sheaf $\eu{O}_X$ and whose group operation is the tensor product of sheaves over $\eu{O}_X$. In spectral algebraic geometry \cite{LurieSAG}, where $X$ is a spectral scheme, the invertible modules over $\eu{O}_X$ form a \emph{space}, and the tensor product equips this space with a coherently commutative operation, thus producing\footnote{Namely, under the equivalence between grouplike coherently commutative spaces and connective spectra, cf. \cite[Theorem 2.3]{May1974}.} a \emph{Picard spectrum} $\mrm{pic}(X)$. An invertible $\eu{O}_X$-module $\eu{L}$ no longer specifies an element of a set, but rather a map of spectra $\eu{L}:\mathbb{S}\to\pic(X)$. Thus one can equip $\eu{L}$ with extra structure by equipping the indicated map with extra structure. For example, the \emph{strict Picard spectrum} of an affine spectral scheme $\mrm{Spec}(R)$, defined by Lawson \cite[Example 15]{Lawson2020} and studied by Carmeli \cite{carmeli2023strict}, consists of Picard elements $\eu{L}:\S\to\pic(R)$ equipped with a factorization through the $0$th Postnikov truncation map $\tau_{\leq 0}:\S\to\Z$. Such objects are of interest because the tensor algebra 
\[
    R\oplus \eu{L}\oplus\eu{L}^2\oplus \cdots
\] 
is a coherently commutative ring spectrum (something which is automatic in classical algebraic geometry) and thus specifies a spectral scheme itself. In this paper we study an intermediate notion: an \emph{$n$-strict Picard element} is a Picard element $\eu{L}:\S\to\pic(X)$ equipped with a factorization through the $n$th Postnikov truncation map $\tau_{\leq n}:\S\to\tau_{\leq n}\S$.\footnote{This notion of $n$-strictness can be defined much more generally for an arbitrary spectrum $X$ in place of the Picard spectrum, cf. \Cref{def:strictness}.} We define the \emph{strictness level} of $\eu{L}$, denoted by $\str(\eu{L})$, to be the least $ n\geq 0$ for which such a factorization exists, or $\infty$ if no such $n$ exists. Applying this definition to the canonical suspension class $[\Sigma R]$ gives a numerical invariant of $\Einf$-rings $\str(R) := \str([\Sigma R]) \in \mathbb{N} \cup \{\infty\}$.

A primary source of interest in such structures comes from the fact $\eu{L}^{\otimes k_n}$ is a strict Picard element for suitable $k_n$, cf. \Cref{prop:expin}. For instance, if $\eu{L}$ is 1-, 2-, resp. 3-strict, then
$
\eu{L}^{\otimes 2},
\eu{L}^{\otimes 4},$ resp. $
\eu{L}^{\otimes 24}
$
is strict. An added interest in 1-strictness comes from the fact that $\eta\in\pi_1\S$ records a generalization of the Koszul sign rule. However, as will be seen below, we present some applications of these ideas well beyond the theory of structured Picard elements, ranging from bordism theory to mathematical physics.





\subsection{Main Results}
Our first main result is a resolution of some conjectures from the 1990s regarding the chromatic homotopy theory of bordism spectra. 

Write $\ko$ for the connective real $K$-theory spectrum, the group completion of symmetric monoidal category of finite dimensional real vector spaces. Recall that the $J$-homomorphism $j:\ko\to\pic(\S)$ sends a vector space $V$ to its stabilized one-point compactification $\S^V$. Finally, write $\ko\l n\r$ for the $(n-1)$-connected cover of $\ko$. The bordism spectrum $\MO\l n\r$ is the Thom spectrum of the composite
\[\ko\l n\r\longrightarrow\ko\xlongrightarrow{J}\pic(\S).\]
In particular, $\MO\l1\r=\MO$ is the usual unoriented bordism spectrum, $\MO\l2\r=\MSO$ is oriented bordism, $\MO\l4\r=\MSpin$ is Spin bordism, and $\MO\l8\r$ is String bordism. Fix a prime $p$. Recall that a basic measure of the complexity of a spectrum $X$ is its \emph{chromatic support}: the subset of $n\in\mathbb{N}$ for which $K(n)_*X\neq0$. The larger this subset, the more complicated is $X$. We focus on the prime 2. Thom \cite[Theorem II.10]{Thom1954} proved that the chromatic support of $\MO$ is empty. Wall \cite[Theorem 5]{Wall1960} showed that the chromatic support of $\MSO$ is $\{0\}$. Anderson-Brown-Peterson \cite{AndersonBrownPeterson1967} showed that the chromatic support of $\MSpin$ is $\{0,1\}$. Hovey and Ravenel \cite[Corollary 5.4(2)]{HoveyRavenel} showed\footnote{Strictly speaking, they only showed that the support is contained in $\{0,1,2\}$. However, folk knowledge of the mod 2 cohomology of $\MO\l 8\r$ (which, incidentally, led to the development of topological modular forms) gives equality of these sets.} that the chromatic support of $\MO\l 8\r$ is $\{0,1,2\}$. This pattern led Ravenel (recorded in \cite[Conjecture 2.1.2(1)]{Hovey}) to make the following conjecture: if $\phi(r)$ denotes the degree of the $r$th nonzero homotopy group of $\bso$, then $\MO\l\phi(r)\r$ has chromatic support $\{0, \dots ,r-1\}$. Hovey and Ravenel \cite[Corollary 5.4]{HoveyRavenel} proved one direction: that the support is contained in $\{0, \dots, r-1\}$. Confidence in the conjecture increased---Hovey \cite[Conjecture 2.1.2(3)]{Hovey} then posed a stronger conjecture: that there exist homotopy ring maps $\MO\l\phi(r)\r\to E_{r-1}$. Rather surprisingly\footnote{Most of the people with whom we shared this result (including ourselves) were surprised to see these conjectures fail. After discussing our proof with Jeremy Hahn, he came up with a second proof using older, ``low-tech'' machinery (e.g. not using the results of \cite{nullstel}) more in line with the methods of \cite{HoveyRavenel}. Thus, it appears that a major obstacle to the resolution of these conjectures was that most people assumed they were true (and so didn't bother attempting to prove the opposite). On the other hand, the concept of strictness level puts the key obstruction right in one's lap.}, these conjectures turn out to fail dramatically.

\begin{introthm}(\ref{cor:main_res_3})
    At the prime 2, the chromatic support of $\MO\l n\r$ is $\{0,1,2\}$ for all $n\geq 8$.
\end{introthm}

Consequently, no ring spectrum whose chromatic support contains 3 admits an orientation by any $\mrm{MO}\langle n \rangle$. The proof is straightforward comparison of the strictness levels of $\mrm{MO}\langle n \rangle$ and the Morava $E$-theories $E_k(L)$ (for an algebraically closed field $L$ of characteristic 2) for various $k$, but the mechanism is bizarre, as we now explain.
There is a canonical $(n-1)$-strict structure on $\Sigma\MO\l n\r$ and strict structures pushforward along $\Einf$-ring maps. On the other hand, recent results of Burklund--Schlank--Yuan imply that if $k$ is in the support of $\MO\l n\r$, then there is an $\Einf$-ring map $f:\MO\l n\r\to E_k(L)$ and, when $k+1 < n$, the space of $(n-1)$-strict Picard elements over $E_k(L)$ has connected components given by $\pi_{k+1}\mathbb S$. Since $f_*\Sigma\MO\l n\r=\Sigma E_k(L)$ is a nontrivial Picard element, as soon as $n$ is large enough that we can take $k=3$, we are obstructed by the fact that $\pi_4\S=0$! Therefore 3 is not in the chromatic support for the indicated $n$, and by a theorem of Hahn \cite{Hahn16} this finishes the proof.

Our next main result is an application in mathematical physics, specifically the theory of topological Jacobi forms. First, recall that the spectrum of \emph{topological modular forms }$\mrm{TMF}$, first constructed by Goerss, Hopkins, and Miller (cf. \cite{Hopkins}) is a spectral algebro-geometric refinement of the classical ring of modular forms, and is intimately related to 2D $\mathcal{N}=(0,1)$ quantum field theories \cite{stolz2011supersymmetric}.  The \emph{$\sigma$-orientation} of $\TMF$ \cite{ando2001elliptic,ando2010multiplicative} is an $\Einf$-ring map
\[\sigma:\mrm{MU}\l 6\r\to \mrm{TMF}\] 
refining the Witten genus, which arises in the study of 2D $\mathcal N=(0,1)$ sigma models \cite{Wit88}.

A closely related invariant is the two-variable elliptic genus of $\SU$-manifolds, which takes values in Jacobi forms and arises in the study of 2D $\mathcal N=(2,2)$ sigma models \cite{KYY94}. Starting from the $\sigma$-orientation, Ando–French–Ganter \cite{AFG} constructed a topological refinement of this genus, called the \emph{Jacobi orientation},
\[
\sigma^\#\colon\mathrm{MSU}\longrightarrow
\TMF^{t\U(1)}.
\]
The target is the $\U(1)$-Tate fixed-point spectrum for the trivial action of $\U(1)$ on $\TMF$. Using the genuine equivariant refinement of $\TMF$   \cite{gepner2023equivariant}, Lin--Yamashita \cite{lin2024topological} produce a refined version of the target, which they call \emph{topological Jacobi forms}
\[\TJF_\infty:=\TMF^{\Phi_{\U(1)}},\]
where the geometric fixed points are taken with respect to the trivial family of subgroups. There is a canonical ``Borel completion'' map $b:\mrm{TMF}^{\Phi_{\U(1)}}\to\mrm{TMF}^{t\U(1)}$, and Lin--Yamashita construct a homotopy ring map called the \emph{topological Jacobi orientation} $\mrm{Jac}_{\U(1)_\infty}$ such that the following diagram commutes in the homotopy category of spectra (cf. \cite[Equation 4.91, Proposition 4.110]{lin2024topological})
\[\begin{tikzcd}
    \mrm{MSU}\arrow[rd, "\sigma^\#"']\arrow[r, "\mrm{Jac}_{\U(1)_\infty}"]&\mrm{TJF}_\infty\arrow[d, "b"] \\
    & \mrm{TMF}^{t\U(1)}\\
\end{tikzcd}.\]

The map $b$ is a map of $\Einf$-rings for formal reasons, and in  \cite{CarmeliLueckeT} it was shown that $\sigma^\#$ admits an $\Einf$-structure. It is thus natural to ask whether $\mrm{Jac}_{\U(1)_\infty}$ can be lifted to an $\Einf$-map as well. On the other hand, both $\mrm{Jac}_{\U(1)_\infty}$ and $\sigma^\#$ are not canonical\footnote{They both, more or less, depend on a choice of $\mrm{MU\l 6\r}$-orientation of $\mrm{TMF}$, of which there are many \cite{NaumannSprang}.}, so one may wonder if there is any way to select a preferred orientation. To this story we add the following:

\begin{introthm}\label{thm_jacobi_or_intro} (\ref{thm_jacobi_or})
    There is a canonical $\Einf$ Jacobi orientation
    \[
        \mrm{MSU}\to \mrm{TJF}_\infty.
    \]
   Moreover, this map admits a canonical unstable refinement---there is a map of graded $\Einf$-ring spectra
    \[\bigoplus_{n\geq0}\Sigma^{-4n}\mrm{MTSU}(2n)\to\bigoplus_{n\geq0}\Sigma^{-4n}\TJF_{2n}.
    \]
    which, suitably localized, recovers the former map in grading 0.
\end{introthm}

This result is proved as a corollary of our proof of the existence of a 1-strict structure on a certain line bundle  $\Theta_{\U(1)}$ over the universal oriented spectral elliptic curve $\Eor$ (cf. \Cref{thm:main_1_strict_theta}), which draws crucially on the work of Lennart Meier \cite{MeierDuals}.

The rest of the paper contains further results regarding partially strict Picard elements over various ring spectra and spectral stacks, including a comparison to a definition of \emph{semi-strict} units in \cite{nullstel}, cf. \Cref{prop:bddcompare}. We highlight two among these as a main result, which are applications in the theory of (equivariant) topological modular forms. Let $\Eor$ be the universal oriented spectral elliptic curve. Recall that for each symmetric bilinear form $B$ on $\Z^n$ there is a line bundle $\eu{L}_B$ on $(\Eor)^{\times n}$, which is a spectral refinement of the Looijenga line bundle on products of classical elliptic curves \cite{gukov2025new}, and that $B$ is called even/odd if it does/does not refine to a quadratic form.

\begin{introthm}(\ref{main_res_4}, \ref{thm:strictness}) We have that
\[
    \str([\Sigma^k \TMF])
    =
    \begin{cases}
        0, & 24\mid k, \\
        3, & 24\nmid k,
    \end{cases}
    \qquad 
    \str(\eu{L}_B)
    =
    \begin{cases}
        0, & B \text{ is even}, \\
        1, & B \text{ is odd}.
    \end{cases}
\]
\end{introthm}

\subsection{Conventions}

We work with $\infty$-categories throughout. For such a category $\eu{C}$ and two objects $X,Y\in\eu{C}$, the symbol $\Map_{\eu{C}}(X,Y)$ denotes the space of morphisms from $X$ to $Y$ in $\eu{C}$. When $\eu{C}$ is stable, the symbol $\map_{\eu{C}}(X,Y)$ denotes the mapping spectrum. We write $\Sp$ for spectra and $\Sp_{\geq 0}$ for connective spectra. For a spectrum $X$, let $X[a,b]:=\tau_{\geq a}\tau_{\leq b}X$. An abelian group $A$ determines an Eilenberg--MacLane spectrum, which we will also denote by $A$. Suspension is denoted by $\Sigma^k$.

For an $\Einf$-ring $R$, we use the lower-case $\mrm{pic}(R)$ and $\gl_1(R)$ to denote the connective spectra of Picard elements and units, while $\Pic(R)$ and $\GL_1(R)$ denote the underlying spaces. That is, 
\[
     \Pic(R)=\Omega^\infty\mrm{pic}(R),\qquad
     \GL_1(R)=\Omega^\infty\gl_1(R),\qquad
     \Omega_{\Sp_{\geq0}}\mrm{pic}(R)\simeq\gl_1(R).
\]
For a spectral stack $X$ over a base $S$, we write $\bPic(X)$ for the relative Picard stack characterized by
\[
    \Map_{/S}(Y,\bPic(X))=\Pic(Y\times_S X).
\]

For a compact Lie group $G$, $BG$ denotes its classifying space and $\mathbf{B}G$ the orbispace associated to the topological stack $[*/G]$ \cite{gepner2023equivariant}.

\subsection{Acknowledgements}
We thank Oren Ben-Bassat, Shachar Carmeli, Jeremy Hahn, Lennart Meier, Beckham Myers, Eric Peterson, Doug Ravenel, Charles Rezk, Tomer Schlank and Vesna Stojanoska for many helpful discussions. We thank Lennart Meier again, for sharing with us the results to appear in \cite{MeierDuals} (which heavily influenced much of Section \ref{sec:tmf_partial_strictness}), and Tomer Schlank again, for sharing an updated version of \cite{nullstel}. We thank Lennart Meier a third time: this project was spurred by him asking whether $\Theta_{\U(1)}$ admits a strict structure.

\subsection{AI Disclosure}
Most of this project was completed before the need for AI disclosures. We used AI only to find and fix typos and minor errors, improve writing, and to search the literature and locate citations.

\section{Partially strict elements}
In this section we define the objects which we will study in the remainder of the paper and study their basic properties. We begin by fixing some terminology. Given a spectrum $X$, an \emph{element} $x\in X$ is a map of spectra $x : \S \longrightarrow X$; its homotopy class $[x]$ is an element of $\pi_0(X)$. A \emph{strict structure} on $x$ is a factorization of $x$ through the Postnikov truncation map
\[
    \begin{tikzcd}
        \S \arrow[r, "x"]\arrow[d, "\tau_{\leq 0}"']
            & X \\
        \Z\arrow[ru, dashed]
    \end{tikzcd}.
\]
The dashed map is then called a \emph{strict element} of $X$. These assemble into a connective spectrum
\[
    X^{\mrm{str}}:=\tau_{\geq 0}\map_{\mrm{Sp}}(\Z, X) .
\]

\begin{example}[Strict units] (\cite[1.6.10]{LurieEll2})
For an $\Einf$-ring $R$, the spectrum of strict units is
    $\mathbb G_m(R):=\gl_1(R)^{\mrm{str}}$. Its underlying space satisfies
    \[
        \Omega^\infty\mathbb G_m(R)
        \simeq\Map_{\Sp}(\Z,\gl_1 R)
        \simeq\Map_{\mrm{CAlg}}(\S[\Z],R).
    \]
    Here $\S[\Z]=\Sigma^\infty_+\Z$ is the spherical group algebra on $\Z$, and the infinite loop structure arises in the last presentation from the coalgebra structure on $\S[\Z]$ provided by the diagonal map of $\Z$.
\end{example}

\begin{example}[Strict Picard elements]\label[example]{ex:linebun} (\cite[Example 15]{Lawson2020}, \cite{carmeli2023strict})
    Let $\eu{C} \in \mrm{CAlg}(\mrm{Pr}^L)$. Its Picard spectrum $\pic(\eu C)$ is the connective spectrum associated to the grouplike $\Einf$-space $\Pic(\eu C) = (\eu{C}^\times)^\simeq$ of tensor-invertible objects and equivalences between them. Its strict Picard spectrum $\G_\mrm{pic}(\eu{C})=\pic(\eu{C})^{\mrm{str}}$ was defined by Lawson and studied by Carmeli. Observe that an invertible object $L\in\eu{C}$ defines a symmetric monoidal functor $F_L:\mrm{Fin}^\times\to\Pic(\eu C)$ and thus an element of $\pic(\eu{C})$, and a strict structure on $L$ corresponds to a factorization of symmetric monoidal functors
    \[
    \begin{tikzcd}
        \mrm{Fin}^\times \arrow[r, "F_L"]\arrow[d, "|-|"']
            & \Pic(\eu C) \\
        \Z\arrow[ru, dashed, "\tilde{F}_L"']
    \end{tikzcd}.
    \]
    
    The colimit of $\tilde{F}_L$ (in $\eu{C})$ is a commutative algebra object in $\eu C$, whose underlying object is $\bigoplus_{k\in\Z}L^{\otimes k}$.
\end{example}



In this paper we consider a relaxed notion of strictness, by replacing $\Z=\tau_{\leq0}\S$ with the  intermediate truncations $\tau_{\leq n}\S$.

\begin{defn}\label[defn]{def:strictness}
    Write $\S[0,n]=\tau_{\leq n}\S$ for $n\geq0$. We define the connective spectrum of \emph{$n$-strict elements} of $X$ as
    \[
        X^{\nstr}:=\tau_{\geq0}\map_{\Sp}(\S[0,n],X).
    \]

The Postnikov filtration of $\S$ induces a filtration
\begin{equation}\label{eq:str_tow}
    X^{\mrm{str}}=X^{\text{0-str}}\longrightarrow X^{\text{1-str}}\longrightarrow X^{\text{2-str}}
    \longrightarrow
    \cdots
\end{equation}
whose colimit we denote by $X^{\kstr{\infty}}$. 
An \emph{$n$-strict structure} on $x$ is a lift of $x$ along
\[
    \Map_{\Sp}(\S[0,n],X)\longrightarrow\Map_{\Sp}(\S,X).
\]
We say that $x$ is \emph{$n$-strict} if such a lift exists. The \emph{strictness level} $\str(x)$ is the least such $n$, or $\infty$ if there is none. 
\end{defn}


The first Postnikov stage $\S[0,1]$ detects the Hopf element $\eta\in\pi_1\S\cong\Z/2$, which records self braiding---in particular, a 1-strict structure includes higher coherence data that encodes a version of the Koszul sign rule.

\begin{prop}
Let $x\colon\S\to\pic(\eu C)$ classify an invertible object of a symmetric monoidal category $(\eu C,\otimes,\mathbf1)$. The induced homomorphism
    \[
        \pi_1\S\longrightarrow\pi_1\pic(\eu C)\cong\pi_0\mrm{Aut}_{\eu C}(\mathbf1)
    \]
    sends $\eta$ to the self-braiding $\beta_x = \eta \cdot x$ of $x$, viewed as an automorphism of the unit by tensoring with $x^{\otimes(-2)}$.
\end{prop}
\begin{proof}
    Since $x$ is an invertible element in $\eu{C}$ it corresponds to a symmetric monoidal functor 
    \[
        \mrm{FinSet}^{\simeq} \simeq \coprod_{n\in\mathbb{N}} B\Sigma_n \longrightarrow \eu{C}, 
        \qquad 
        n \mapsto x^{\otimes n}
    \]
    with $\Sigma_n$ acting by permuting the tensor factors. In particular, the transposition in $\Sigma_2$ acts on $x^{\otimes 2}$ by the self-braiding. Tensoring with $x^{\otimes(-2)}$ gives an automorphism
    \[
        \beta_x : \mathbf{1}_\eu{C} \longrightarrow \mathbf{1}_{\eu{C}}.
    \]
    On the other hand $\mrm{FinSet}^\simeq$ is the free $\Einf$-space with one generator and its group completion is $\Omega^\infty \S$ by the Barratt--Priddy--Quillen theorem. The class $\eta \in \pi_1 \S$ is, geometrically, given by the composition
    \begin{equation}
    \label{eq:eta}
        S^1 \longrightarrow B\Sigma_2 \hookrightarrow \coprod_{n\in \mathbb{N}} B\Sigma_n \longrightarrow \Omega^\infty \S \xrightarrow{n \mapsto n-2} \Omega^\infty \S.
    \end{equation}
    Indeed, $\pi_1 \S \cong \pi_1 (B\Sigma_\infty)^+ \cong \Sigma_\infty/A_\infty \cong \Z/2$ and the last isomorphism is implemented by the sign of a permutation. In particular, the generator $(1~2)$ of $\Sigma_2$ has sign $-1$ and thus the  composition (\ref{eq:eta}) is non-zero in $\pi_1 \S$ which then must correspond to the unique non-zero class $\eta \in \pi_1 \S$.  But the image of (\ref{eq:eta}) in $\eu{C}$ is precisely the map $\beta_x: \mathbf{1}_\eu{C} \longrightarrow \mathbf{1}_{\eu{C}}$ above.
\end{proof}
This is the first obstruction to the existence of a strict structure on $x$. 

\begin{prop}
\label[prop]{prop:etaobs}
    With $\eu{C} = \mrm{Sp}$  we have that $\beta_{\Sigma \S} = -1$. As a consequence, for any \emph{stable} symmetric monoidal category $(\eu{C}, \otimes, \mathbf{1}_\eu{C})$ we have $\beta_{\Sigma \mathbf{1}_\eu{C}} = -1$.
\end{prop}
\begin{proof}
The twist of $S^1\wedge S^1\simeq S^2$ exchanges two real coordinates, so it has degree $-1$. Applying the exact symmetric monoidal functor from finite spectra to $\eu C$ carrying $\S$ to $\mathbf1_{\eu C}$ gives the second assertion.
\end{proof}

\begin{rem}
\label[rem]{rem:char2}
Note that it is possible that this obstruction vanishes: this happens if and only if $-1 = 1$ in $\pi_1 \Pic(\eu{C})$, i.e., if $\pi_0\mrm{End}(\mathbf{1}_\eu{C})$ is a ring of characteristic 2.
\end{rem}

\subsection{Increasing and decreasing strictness}

Given a spectrum $Y$, recall that the \emph{exponent} \cite{mathew2016torsion} of $Y$ is given by
\[
    \exp(Y) := \min\{ d > 0 \mid d \cdot \mrm{id}_Y = 0\}.
\]

\begin{prop}\label[prop]{prop:expin}
For $0\leq i\leq n$, set $d_i^n=\exp(\S[i+1,n])$.
If $x$ is $n$-strict, then $d_i^n x$ is $i$-strict. Moreover,  multiplication by $d_i^n$ on $X^{\nstr}$ factors through $X^{i\text{-}\mrm{str}}$. The number $d_i^n$ is the optimal universal integer with this property.
\end{prop}
\begin{proof}
    The map 
    \[
        [\S[0,n],\S[0,n]]\longrightarrow 
        [\S[i+1,n],\S[0,n]]\cong [\S[i+1,n], \S[i+1,n]]
    \]
sends the identity to $\mrm{id}_{\S[i+1,n]}$. The exact sequence
    \[
        [\S[0,i],\S[0,n]]\longrightarrow[\S[0,n],\S[0,n]]\longrightarrow[\S[i+1,n],\S[0,n]]
    \]
    therefore identifies the least positive multiple of $\mrm{id}_{\S[0,n]}$ factoring through $\S[0,i]$ with $\exp(\S[i+1,n])$. This is universal by postcomposition, and necessary by testing the element $\S\to \S[0,n]$.
\end{proof}

\begin{rem}
    The number $d_i^n$ always divides
    $\prod_{j=i+1}^n \exp \pi_j(\S)$ and is in particular finite.
\end{rem}

\begin{example}\label[example]{ex:exponent}
    The first few values of $d_0^n = \exp \S[1,n]$ are 
    \[
        d_0^1=2,\qquad d_0^2=4,\qquad d_0^3=24.
    \]
    The first equality is immediate, and $d_0^2\mid4$ follows from the two Postnikov layers. The reverse divisibility follows from \Cref{prop:ko_min} below: $\Sigma\KO$ is $2$-strict, whereas $\Sigma^2\KO$ is not strict.

    Since the 3-primary part of $\pi_*\S[1,3]$ is $\Z/3$, to prove that $\exp \S[1,3] = 24$ it suffices to show that $\exp \S_2[1,3] = 8$. The previous computation shows that there is a degree 4 map $\Z \longrightarrow \S_2[0,2]$. To extend it to $\S_2[0,3]$ we compute the obstruction group
        \[
            [\Z, \Sigma^4 \Z/8] \cong \Z/2.
        \]
        Indeed, integral cohomology operations at the prime $p$ are all determined by Steenrod operations and the Bockstein. So
        \[
            [\Z_{2}, \Sigma^4 \Z_{2}]
            =
            0,
            \qquad 
            [\Z_{2}, \Sigma^5 \Z_{2}]
            \cong
            \Z/2\{\beta_2\Sq^4\rho_2\},
        \]
        from which we get the result via the cofiber sequence $\Z_2 \to \Z_2 \rightarrow \Z/8$.

\end{example}

The converse to the above does not hold in general: for example, while $[\Sigma^2 \KU] = [\KU]$ is strict in $\pic(\KU)$, the class $[\Sigma\KU]$ is 2-strict but not 1-strict. See \textsection\ref{sec:suspension} for this and various other examples. Nevertheless, we do have the following partial converse if we impose additional invertibility assumptions.

\begin{prop}
\label[prop]{prop:multm}
    If multiplication by $m$ is an equivalence on $\tau_{\geq n+1} X$, then $x$ is $n$-strict if and only if $mx$ is $n$-strict.
\end{prop}
\begin{proof}
The obstruction to an $n$-strict structure on $x$ is the restriction of $x$ to $\tau_{\geq n+1}\S$. It belongs to
    \[
        [\tau_{\geq n+1}\S,X]\cong
        [\tau_{\geq n+1}\S,\tau_{\geq n+1}X].
    \]
    Multiplication by $m$ is an equivalence on $\tau_{\geq n+1} X$, hence an automorphism of this group and carries the obstruction for $x$ to that for $mx$.
\end{proof}

\begin{cor}\label[cor]{cor:converse}
    If multiplication by $d_i^n$ is an equivalence on $\tau_{\geq n+1} X$, then $x$ is $n$-strict if and only if $d_i^n x$ is $i$-strict. If furthermore multiplication by $d_i^n$ is an equivalence on $\tau_{\geq i+1} X$, then $x$ is $n$-strict if and only if $x$ is $i$-strict. 
\end{cor}
\begin{proof}
    The forward implication in the first part follows from \Cref{prop:expin}. Conversely, if $d_i^n x$ is $i$-strict, it is also $n$-strict, so \Cref{prop:multm} applies at level $n$. Under the stronger hypothesis the same proposition applies at level $i$ as well.
\end{proof}

\subsection{Stabilization and comparison with $\bdd(-)$}
\label{sec:comparison}

Recall from \cite{nullstel} the following. 
\begin{defn}
    Let 
    $
        \Sp_{\geq 0}^\mrm{bdd}:=\bigcup_{n} \Sp_{[0,n]}\subset \Sp_{\geq 0}
    $
    be the subcategory of connective spectra given by those that are bounded above, and let $(\Sp_{\geq 0}^\mrm{bdd})^\mrm{loc}$ be the localizing subcategory generated by these spectra. Its inclusion $i: (\Sp_{\geq 0}^\mrm{bdd})^\mrm{loc} \hookrightarrow \Sp_{\geq 0}$ has a right adjoint $\gamma$. Define
    \[
        \Gamma^{\mrm{bdd}}(-) : \Sp_{\geq 0} \longrightarrow \Sp_{\geq 0},
        \qquad 
        X \mapsto i\gamma (X).
    \]
\end{defn}
The counit $\Gamma^\mrm{bdd}(X) \longrightarrow X$ has the following universal property. For every $Z \in (\Sp_{\geq 0}^\mrm{bdd})^\mrm{loc}$ we have
\[
    \mrm{Map}_{\Sp_{\geq 0}}(Z, X) \simeq \Map_{\Sp_{\geq 0}}(Z, \Gamma^\mrm{bdd}(X)). 
\]

We prove the following general result about the relationship between $\bdd(X)$ and $X^{\kstr{\infty}}$. 
\begin{prop}\label[prop]{prop:bddcompare}
Let $X$ be a connective spectrum. Suppose that, for some $h\geq 0$,
    \begin{equation}\label{eq:assumption}
        \Map_\Sp(\Sigma^{h+1} A,X)\simeq *
        \qquad\text{for every finite abelian group }A.
    \end{equation}
    Then we have natural equivalences
    \[
        X^{\kstr{h}}
        \simeq
        X^{\kstr{\infty}}
        \simeq
        \bdd(X).
    \]
\end{prop}
\begin{proof}

    Note that there is a $\S[0,h]$-module structure on $\map_{\Sp}(\S[0,h], X)$. Since $\S[0,h]$ is connective, its connective cover $X^{\kstr{h}}$ inherits a module structure. Connective modules are generated under colimits by nonnegative suspensions of $\S[0,h]$. The forgetful functor preserves these colimits, so $X^{\kstr{h}}$ lies in the colimit closure of bounded connective spectra.
    
    The universal property of $\bdd(X)$ in the colimit closure of connective bounded spectra is that
    \begin{equation}\label{eqn:univ_prop}
        \Map_{\Sp}(Y,\bdd(X)) \simeq \Map_{\Sp}(Y,X)
    \end{equation}
    for all connective spectra $Y$ that are bounded above. It suffices to show that the same universal property is shared by $X^{\kstr{h}} = \map_{\Sp}(\S[0,h], X)_{\geq 0}$. Since $\Map_{\Sp}(Y, X^\kstr{h}) \simeq \Map_\Sp(Y \otimes\S[0,h], X)$, there is a fiber sequence
    \begin{equation}\label{eq:fib_seq}
        \Map_{\Sp}(Y, X^{\kstr{h}}) 
        \longrightarrow 
        \Map_{\Sp}(Y,X) 
        \longrightarrow 
        \Map_{\Sp}(Y\otimes \tau_{\geq h+1}\S, X)
    \end{equation}
    and it suffices to show that the term on the right of \eqref{eq:fib_seq} is contractible. Since $Y$ is bounded above and connective, Postnikov induction reduces the claim to showing that the mapping space $\Map_{\Sp}(\Sigma^j B \otimes \tau_{\geq h+1}\S, X)$ is contractible for all $B$. Since $\Sigma^j B \otimes \tau_{\geq h+1} \S$ is an $h$-connected $\Z$-module with torsion homotopy groups, we are reduced to showing that 
    \[
        \Map_{\Sp}(\Sigma^m C, X)
        \simeq *
    \]
    for all $m \geq h+1$ and torsion abelian groups $C$. It suffices to show this for $m=h+1$. But every torsion abelian $C$ is a colimit of its finite subgroups so we have established the universal property \eqref{eqn:univ_prop} by the assumption \eqref{eq:assumption}.

    Finally, note that the same argument shows $X^\kstr{m} \simeq \bdd(X)$ for all $m \geq h+1$, hence     
    \[
        X^{\kstr{h}}
        \simeq
        \operatorname*{colim}_{m}X^{\kstr{m}}
        \simeq
        \bdd(X),
    \]
    as claimed.
\end{proof}

    Note that for each finite $h$ the functor $(-)^{\kstr{h}}$ preserves small limits in $\Sp_{\geq0}$. Neither $(-)^{\kstr{\infty}}$ nor $\bdd$ preserves all such limits. Nevertheless, the assumption \eqref{eq:assumption} is closed under limits, so \Cref{prop:bddcompare} gives the following result.

\begin{cor}
    Both $(-)^{\kstr{\infty}}$ and $\bdd$ preserve the limit of any small diagram of connective spectra satisfying \eqref{eq:assumption} on objects for a fixed $h$.
\end{cor}

    In particular, if a group $G$ acts on a connective spectrum $X$ satisfying \eqref{eq:assumption}, then $\bdd(X^{hG})\simeq \bdd(X)^{hG}$, with fixed points taken in $\Sp_{\geq0}$.

\begin{defn}\label[defn]{def:higher_units}
Let $R$ be an $\Einf$-ring spectrum. A \emph{higher units spectrum} for $R$ is a spectrum $\mathcal{I}_R$ such that
\[
    \tau_{\geq 0} \mathcal{I}_R \simeq \gl_1(R).
\]
Write 
\[
    \mathcal{I}_n(R) := \tau_{\geq 0}\Sigma^n \mathcal{I}_R.
\]
\end{defn}
Note that we do not specify the higher deloopings $\mathcal{I}_n(R)$. For example, taking  $\mathcal{I}_n(R) = (n\mrm{Mod}_R^\times)^{\simeq}$ provides a natural example for reasonable definitions of $n\mrm{Mod}_R$. But one may equally well take $\mathcal{I}_n(R)$ to be $\Sigma^n \gl_1(R)$.

\begin{thm}\label[thm]{thm:comparison}
    Let $R$ be an $\Einf$-ring spectrum. Suppose that, for some $h\geq 0$ and every finite abelian group $A$,
    \begin{equation}\label{eq:emvanishing}
        R\otimes \Sigma^\infty K(A,h+1) \simeq 0.
    \end{equation}
    Then we have
    \[
        \mathcal{I}_n(R)^{\kstr{(h+n)}}
        \simeq
        \mathcal{I}_n(R)^{\kstr{\infty}}
        \simeq
        \Gamma^{\mathrm{bdd}}(\mathcal{I}_n(R)).
    \]
\end{thm}
\begin{proof}
    According to \Cref{prop:bddcompare}, it suffices to show that $\Map_{\Sp}(\Sigma^{h+n+1} A, \mathcal{I}_n(R)) \simeq *$ for every finite abelian group $A$. We compute
    \[
    \begin{aligned}
        \Map_{\Sp}(\Sigma^{h+n+1} A, \mathcal{I}_n(R))
        & \simeq 
        \Map_{\Sp}(\Sigma^{h+1} A, \Omega^n\mathcal{I}_n(R))\\
        & \simeq 
        \Map_{\Sp}(\Sigma^{h+1} A, \gl_1(R))\\
        & \simeq 
        \Map_{\mrm{CAlg}_R}(R\otimes \Sigma^\infty_+ K(A,h+1), R)\\
        & \simeq 
        \Map_{\mrm{CAlg}_R}(R, R)\\
        &
        \simeq *.
    \end{aligned}
    \]
\end{proof}

\begin{example}
For a fixed $h\geq 0$, every $R$ such that $R_{p}$ is $L_h^f$-local for all primes $p$ satisfies the condition \eqref{eq:emvanishing}. Indeed, this is a direct consequence of $T(n)$-local ambidexterity \cite[Theorem 5.3.5]{carmeli2022ambidexterity}. This family includes, e.g., all algebras over $\S_{T(h)}$ and $\S_{K(h)}$, $\KO$, $\KU$, $\TMF$, and $\mrm{Tmf}$.
\end{example}

For $p$-complete $R$, there is in fact a stronger boundedness statement.

\begin{prop}
If $R$ is $L_h^f$-local and $p$-complete, then 
\[
    \mathcal{I}_n(R)^{\kstr{k}} \in \Sp_{[0,h+n+1]}
\]
for all $n,k\geq 0$. 
\end{prop}
\begin{proof}
    Indeed, the case $n=0$ and $k=0$ reduces to $\gl_1(R)^{\mrm{str}} \in \Sp_{[0,h+1]}$, which follows from the same argument as in \cite[Lemma 4.6]{carmeli2024maps}. Next, we induct on $k$ using
\[
    \gl_1(R)^{\kstr{(k-1)}}
    \longrightarrow
    \gl_1(R)^{\kstr{k}}
    \longrightarrow
    \tau_{\geq 0}\map_{\Sp}(\Sigma^{k}(\pi_k \S), \gl_1(R)).
\]
Since $\pi_k\mathbb S$ is finite for $k \geq 1$, the last term in the fiber sequence has no homotopy in degrees greater than $h-k$, so that every stage $\gl_1(R)^{\kstr{k}}$ is $(h+1)$-truncated. Finally, the statement for $\mathcal{I}_n(R)^{\kstr{k}}$ with $n>0$ follows formally from the $n=0$ case.    
\end{proof}

\begin{example}
    According to \cite[Theorem 8.22]{nullstel}, for Morava $E$-theory $E_h(L)$ where $L$ is algebraically closed, there is an equivalence
    \[
        \bdd(\gl_1(E_h(L)) )
        \simeq 
        \gl_1(E_h(L))^{\kstr{h}}
        \simeq 
        \tau_{\geq 0}\Sigma^{h+1}I_{\Z_p} \oplus L^\times.
    \]
\end{example}

\section{Affine examples: Picard elements of ring spectra}
\label{sec:suspension}

Recall that in \Cref{def:strictness}, we defined the \emph{strictness level} of a class $[x]\in \pi_0 X$ as the minimal $n$ such that $[x]$ lifts to $\pi_0 X^{\nstr}$. This allows us to define the following invariant of an $\Einf$-ring spectrum $R$.

\begin{defn}
For an $\Einf$-ring $R$, regard $[\Sigma R]$ as a class in $\pi_0 \pic(R)$. We write 
\[
\begin{aligned}
    \str(R) 
    &:= \str([\Sigma R])\\ 
    &= \min\{ k \mid [\Sigma R] \text{ admits a $k$-strict structure in $\pic(R)$}\} \in \N \cup \{ \infty \}
\end{aligned}
\]
for the strictness level of the canonical suspension class $[\Sigma R]$.    
\end{defn}

In this section we will compute the invariant $\str(R)$ for various $R$. We summarize the results below. 

\begin{thm}\label[thm]{thm:strictness_table}
We have the following values of $\str(R)$ for selected $\Einf$-ring spectra $R$\footnote{See \Cref{def:son} for the definition of $s_\O(n)$. The result for Morava $E$-theories at odd primes and the infinite strictness at the prime $2$ for $n\geq 3$ hold more generally for any form over a perfect field of the indicated characteristic.}:
\begin{table}[htbp!]
    \centering
    \setlength{\tabcolsep}{5pt}
    \begin{tabular}{@{}cccccccc@{}}
        $R$
        & $\S$
        & $\mrm{MO}\langle n\rangle$
        & $\MU_p$
        & \shortstack{$E_n(L)$\\$\mrm{char}(L)=2$}
        & \shortstack{$E_n(L)$\\$\mrm{char}(L)\neq 2$}
        & $\KU,\ \KO$
        & $\TMF$ \\
        \midrule
        $\str(R)$
        & $\infty$
        & $\leq s_{\mrm{O}}(n)$
        & $\begin{cases}
            \infty, & p=2,\\
            1,      & p\neq 2
          \end{cases}$
        & $\begin{cases}
            n+1,    & n\leq 2,\\
            \infty, & n>2
          \end{cases}$
        & $1$
        & $2$
        & $3$ \\
    \end{tabular}
    \label{tab:strictness}
\end{table}
\end{thm}

The following fact, while elementary, will be repeatedly used in this section.
\begin{lem}\label[lem]{lem:strineq}
    If there is a map of $\Einf$-ring spectra $R \longrightarrow S$, then $\str(R) \geq \str(S)$.
\end{lem}
\begin{proof}
    The map induces $\pic(R) \longrightarrow \pic(S)$, which sends $\Sigma R$ to $\Sigma S$, so $\Sigma R$ admitting an $n$-strict structure implies the same for $\Sigma S$.
\end{proof}

\begin{rem}
    One may understand the notion of a $k$-strict structure on $[\Sigma R]$ using Thom spectra as follows. Set
    \[
        \mathbb{M}_k := \mrm{Th}\bigl(\tau_{\geq k+1}\S \longrightarrow \S \mathrel{\xrightarrow{[\Sigma \S]}} \pic(\S)\bigr).
    \]
    By \cite{ando2014categorical}, we have an equivalence
    \[
        \{k\text{-strict structures on $[\Sigma R]$}\}
        \simeq 
        \Map_{\Einf}(\mathbb{M}_k, R).
    \]
    From this point of view, the invariant $\str(R)$ can be understood as
    \[
        \str(R) := \min\{ k \mid \text{ there exists an $\Einf$-orientation $\mathbb{M}_k\longrightarrow R$}\}.
    \]
\end{rem}

\begin{prop}\label[prop]{prop:conncov}
    We have $\str(\tau_{\geq 0} R) = \str( R)$.
\end{prop}
\begin{proof}
    By the above $\str(\tau_{\geq 0} R)\geq \str(R)$. But note also that $\tau_{\geq 1}\pic(\tau_{\geq 0} R) \simeq \tau_{\geq 1}\pic(R)$ and hence the obstruction groups $[\tau_{\geq k+1}\S, \pic(\tau_{\geq 0} R)]$ and $[\tau_{\geq k+1}\S, \pic(R)]$ are always isomorphic.
\end{proof}

\subsection{Bordism spectra} In this section we consider the case of bordism spectra. 

\begin{example}

    Consider $\Sigma \S\in\pi_0\pic(\S)$. We claim that it does not admit an $n$-strict lifting for any $n$.  By \cite{carmeli2023strict}, the map
    \[
        \pic(\S)^{\kstr{0}} \simeq \widehat{\Z} \longrightarrow \pic(\S)
    \]
    is the zero map on homotopy groups. In particular, $\Sigma^i \S$ does not admit a strict structure for any $i>0$. On the other hand, if $\Sigma\S$ admitted an $n$-strict lift, then some $\Sigma^i \S$ would admit a strict structure by \Cref{prop:expin}, a contradiction.
    
\end{example}

\begin{defn}\label[defn]{def:son}
For $n\geq1$, let $s_{\O}(n)$ be the least integer $k\geq0$ such that the fiber of the rationalization map
\[
    \ko[0,n-1]\longrightarrow\bigl(\ko[0,n-1]\bigr)_{\Q}
\]
is $k$-truncated. Define $s_{\U}(n)$ in the same way with $\ku$ in place of $\ko$.
\end{defn}

Bott periodicity gives both explicitly. The first few values are recorded as follows.
\[
\begin{array}{c|cccccccc}
 n & 1 & 2 & 3\text{--}4 & 5\text{--}6 & 7\text{--}8 & 9 & 10 & 11\text{--}12\\
 \hline
 s_{\O}(n)&0&1&2&3&3&7&9&10\\
 s_{\U}(n)&0&0&1&3&5&7&7&9
\end{array}
\]

\begin{lem}\label{lem:rationalization}
Let $X$ be a connective spectrum and let $k\geq0$. If the fiber of $X\to X_{\Q}$ is $k$-truncated, then the canonical map
\[
    \Map_{\Sp}(\S[0,k],X)\xrightarrow{\simeq}\Omega^\infty X
\]
is an equivalence. 
In particular, every element of $X$ admits a canonical $k$-strict structure.
\end{lem}
\begin{proof}
The spectrum $\tau_{\geq k+1}\S$ is rationally trivial. Hence
\[
    \Map_{\Sp}(\tau_{\geq k+1}\S,X)
    \simeq
    \Map_{\Sp}\bigl(\tau_{\geq k+1}\S,\fib(X\to X_{\Q})\bigr)
    \simeq *,
\]
where the last equivalence follows by truncation. Applying $\Map_{\Sp}(-,X)$ to the cofiber sequence $\tau_{\geq k+1}\S\to\S\to\S[0,k]$ proves the claim.
\end{proof}

\begin{prop}
\label[prop]{prop:thomstrict}
Given any $\Einf$-ring spectrum $R$, we have:
\begin{enumerate}
    \item An $\Einf$-orientation $\MO\langle n \rangle \longrightarrow R$ implies that 
    \[
        \text{$\Sigma R$ is canonically }s_{\O}(n)\text{-strict}.
    \] 
    \item An $\Einf$-orientation $\MU\langle n \rangle \longrightarrow R$ implies that 
    \[
        \text{$\Sigma^2 R$ is canonically }
            s_{\U}(n)\text{-strict}.
    \]
\end{enumerate}
\end{prop}
\begin{proof}
An $\Einf$-orientation $\MO\langle n\rangle\to R$ gives a factorization
\[
    \S\longrightarrow\ko[0,n-1]\longrightarrow\pic(R)
\]
of $[\Sigma R]$. By \Cref{lem:rationalization}, the first arrow factors through $\S[0,s_{\O}(n)]$ up to contractible choice. Composing with the second arrow gives the claimed structure. The same argument with the complex $J$-homomorphism and $\ku[0,n-1]$ gives the $s_{\U}(n)$-strict structure on $[\Sigma^2 R]$.
\end{proof}

\begin{example}
    An $\Einf$-orientation of $R$ by a Thom spectrum induces the following structures on the suspension classes of $R$:
    \begin{center}
        \renewcommand{\arraystretch}{1.15}
        \begin{tabular}{@{}ccc@{}}
            Orientation & Invertible $R$-module & Strict structure \\
            \midrule
            $\MO$             & $\Sigma R$ & 0-strict     \\
            $\MSO$            & $\Sigma R$ & $1$-strict \\
            $\mrm{MSpin}$     & $\Sigma R$ & $2$-strict \\
            $\mrm{MString}$   & $\Sigma R$ & $3$-strict \\
            \midrule
            $\MU$                  & $\Sigma^2 R$ & 0-strict     \\
            $\Msu$                 & $\Sigma^2 R$ & $1$-strict \\
            $\MU\langle 6 \rangle$ & $\Sigma^2 R$ & $3$-strict \\
            \midrule
            $\mrm{MSpin}^c$   & $\Sigma R$ & $2$-strict \\
                              & $\Sigma^2 R$ & 0-strict     \\
        \end{tabular}
    \end{center}
    In the $\mrm{MSpin}^c$ case, the two structures are induced
    by restriction along
    $\mrm{MSpin}\to\mrm{MSpin}^c$ and
    $\MU\to\mrm{MSpin}^c$, respectively.
\end{example}

\begin{cor}
    If $R$ admits an $\Einf$-orientation $\MU \to R$ and $R\in \mrm{Sp}[\frac{1}{2}]$, then $\Sigma R$ is 1-strict.
\end{cor}
\begin{proof}
    By complex orientability, $\Sigma^2 R$ is 0-strict and \Cref{cor:converse} gives 1-strictness of $\Sigma R$.
\end{proof}

\begin{prop}
\label[prop]{ex:MU}
For every odd prime $p$ we have $\str(\MU_p)=1$, while $\str(\MU_2)=\str(\MU)=\infty$.
\end{prop}
\begin{proof}
     Take $R=\MU_p$ with $p\neq 2$ and consider $\Sigma \MU_p$. According to \Cref{cor:converse}, if 2 is invertible in $R$ and $\Sigma^2 R\in\Pic(R)$ is 0-strict then $\Sigma R$ is 1-strict. Strictness is obstructed by $2\neq0$. For $\MU_2$, we apply the chromatic Nullstellensatz and the lower bound of strictness of $E_n(L)$ at the prime 2 in \Cref{cor:lowerbound} to see that $\str(\MU_2) = \str(\MU) = \infty$. 
\end{proof}

\subsection{Morava $E$-theories}
\label{sec:morava}

In this section we compute the strictness of $\Sigma E_n(L)$, where $E_n(L)$ stands for Morava $E$-theory for an \emph{algebraically closed} field $L$ of characteristic $p$. The main result of \cite{nullstel} indicates that those theories behave like algebraically closed fields in chromatic homotopy theory, and thus serve as a convenient way to bound the strictness of $R$. We will always use $\pic(E_n(L))$ to denote $\pic(\mrm{Mod}^\wedge_{E_n(L)})$ as in \cite{nullstel}.

The following facts about Morava $E$-theories will be used repeatedly:

\begin{thm}[{\cite[Proposition 8.14 and Theorem 8.17]{nullstel}}]\label[thm]{thm:strictunits}
    Let $n\geq1$ and let $L$ be an algebraically closed field of characteristic $p>0$.
    We have an equivalence of connective $\Z$-modules
    \begin{equation}\label{eqn:Z_eq}
        \mrm{Hom}_{\Sp_{\geq 0}} (\Z, \pic E_n(L)) \simeq \Sigma^{n+2}\Z_p \oplus \Sigma L^\times.
    \end{equation}
    Furthermore, we have a natural equivalence
    \begin{equation}\label{eqn:torsion_eq}
        \mrm{Hom}_{\Sp_{\geq 0}}(H, \pic E_n(L) )
        \simeq 
        \Sigma^{n+1}H^*
    \end{equation}
    where $H$ is a $p$-torsion abelian group and $H^*$ denotes the Pontryagin dual of $H$.
\end{thm}

\subsubsection{The case $\mrm{char}(L) = 2$}

\begin{prop}\label{prop:lowerbounden}
    Let $L$ be an algebraically closed field of characteristic $2$. We have for all $n\geq 1$ and $m\geq 0$ that
    \begin{equation}\label{eqn:mappingzero}
        [\S[0,m], \pic(E_n(L))] = 0 \qquad 0 \leq m \leq n.
    \end{equation}
    Furthermore, if $\pi_{n+1}\mathbb{S}_2=0$, then $[\mathbb S[0,m],\pic(E_n(L))]=0$ for every finite $m\geq 0$.
\end{prop}

\begin{proof}
    Proceed by Postnikov induction on $\S[0,m]$.   We have a cofiber sequence
    \[
            \S[1,m]\longrightarrow
                 \S[0,m]\longrightarrow
                     \Z 
    \]
    which induces an exact sequence
    \[
            [\S[1,m], \pic E_n(L)]
                \longleftarrow {[\S[0,m], \pic E_n(L)]} 
                     \longleftarrow [\Z, \pic E_n(L)].
    \]
    But
    $
        [\Z, \pic E_n(L)]
        =
        0
    $
    by the strict Picard group computation of \cite{nullstel}, so we reduce to analyzing $[\S[1,m], \pic(E_n(L))]$. Again, consider
    \[
        [\S[2,m], \pic E_n(L)]
            \longleftarrow 
        {[\S[1,m], \pic E_n(L)]} 
            \longleftarrow 
        [\Sigma \Z/2, \pic E_n(L)].
    \]
    Since $\Z/2$ is 2-torsion, we may use \eqref{eqn:torsion_eq} to see that $[\Sigma(\Z/2), \pic E_n(L)] = \pi_0\Sigma^n(\Z/2)^* = 0$. This further reduces us to understanding
    \[
        [\S[2,m], \pic E_n(L)]
        \cong 
        [\S[2,m], \pic(E_n(L))_{\geq 2}].
    \]
    Note that $\pi_*\pic E_n(L)_{\geq 2} \cong \pi_{*-1}E_n(L)$ for $*\geq 2$ is 2-complete, so we can 2-complete the left-hand side as well. By iteratively applying \eqref{eqn:torsion_eq} along the Postnikov tower of $\S_2[2,m]$,  we see that the only potentially nonzero contribution comes from the layer $\S_2[n+1,n+1]$, for which
    \[
        [\mathbb S_2[n+1,n+1],\pic(E_n(L))]
        \cong(\pi_{n+1}\mathbb S_2)^*.
    \]
    This layer is absent if $ m\leq n$, and its contribution vanishes if $\pi_{n+1}\mathbb S_2=0$. 
\end{proof}

Taking $m=n$ in \eqref{eqn:mappingzero} we get that
\[
    [\S[0,n], \pic E_n(L)] =0,
\]
which immediately implies the following.

\begin{cor}\label[cor]{cor:lowerbound}
For $n\geq1$ and $L$ algebraically closed of characteristic $2$,
    \begin{equation}\label{eq:lowerbd}
        \str(E_n(L)) \geq n+1.
    \end{equation}
\end{cor}

Equality in \eqref{eq:lowerbd} holds at heights $1$ and $2$. Indeed, the multiplicative formal group and the formal group of a supersingular elliptic curve over $L$ represent the two respective heights. The maps $\KU\to E_1(L)$ and $\TMF\to E_2(L)$ therefore supply $\Einf$-orientations by $\MSpin$ and $\mrm{MString}$, respectively, via the Spin and String orientations \cite{ando2010multiplicative}.  This pattern changes at height $3$.

\begin{prop}\label[prop]{ex:enht3}
    At $p=2$, fix $n\geq 3$. Then the class $\Sigma E_n(L) \in \pic E_n(L)$ is not $m$-strict for any finite $m$, i.e.,
    \[
        \str(E_n(L)) = \infty \text{ for all $n\geq 3$}.
    \]
\end{prop}
\begin{proof}
    The case $n=3$ with $L$ algebraically closed follows immediately from \Cref{prop:lowerbounden} since $\pi_4\S = 0$. 
    For $n>3$ note that $L_{T(3)}E_n(L)\simeq L_{K(3)}E_n(L)\neq0$. Thus the chromatic Nullstellensatz \cite[Theorem D]{nullstel} provides a map $E_n(L)\longrightarrow E_3(L')$ for some algebraically closed field $L'$. Applying \Cref{lem:strineq} gives the result.
\end{proof}

Following \cite[Definition~9.1]{nullstel}, we take the \emph{chromatic support} of $R$ at a prime $p$ to be the set
\[
    \mrm{supp}_p(R) := \{h\geq0\mid T(h)\otimes R\neq0\}.
\]
This set is downward closed for $\Einf$-rings by \cite[Theorem~1.1]{Hahn16}.

\begin{cor}\label{cor:supportbound}
    Let $R$ be an $\Einf$-ring and let $h$ belong to its chromatic support at the prime $2$. Then
    \[
        \str(R)\geq
        \str(E_h(L))
        =
        \begin{cases}
            h+1, & h\leq 2,\\
            \infty, & h>2.
        \end{cases}
    \]
\end{cor}

\begin{cor}\label{cor:main_res_3}
    All $\MO\langle m \rangle$ have chromatic support at most 2 at the prime 2, i.e., $T(n)\otimes \MO\langle m \rangle \neq 0$ only if $n\leq 2$.
\end{cor}
\begin{proof}
    We have shown that each $\Sigma \MO\langle m \rangle$ is $k$-strict for some finite $k$ by \Cref{prop:thomstrict}. Combining this with \Cref{cor:supportbound} gives the result.
\end{proof}

On the other hand, since $\MO\langle 8 \rangle$ has chromatic support 2 and $\MO\langle m \rangle \longrightarrow \MO\langle 8 \rangle$ for $m\geq 8$, all such $\MO\langle m \rangle$ have chromatic support equal to 2 at $p=2$.  The computation from \cite[Corollary 5.4]{HoveyRavenel}, combined with \Cref{cor:main_res_3}, yields
\[
    \langle\MO\langle m\rangle_{(2)}\rangle
    =\langle\F_2\rangle\vee
    \bigvee_{0\leq i\leq 2}\langle K(i)\otimes\MO\langle m\rangle\rangle.
\]
We summarize the situation in the following table:
\[
\begin{array}{c|c|c|c}
m & \text{Thom spectrum} & \text{Chromatic support at }p=2 & \text{Bousfield class at $p=2$}\\
\hline
1           & \mrm{MO}                  & \varnothing & \langle \F_2\rangle \\
2           & \mrm{MSO}                 & \{0\} & \langle \mrm{BP}\langle  0 \rangle\rangle \\
3\leq m\leq4 & \mrm{MSpin}              & \{0,1\} &\langle  \mrm{BP}\langle 1 \rangle \rangle\\
5\leq m\leq8 & \mrm{MString}            & \{0,1,2\} & \langle \mrm{BP}\langle 2 \rangle\rangle \\
m\geq9      & \mrm{MO}\langle m\rangle & \{0,1,2\}& \langle \mrm{BP}\langle 2 \rangle \rangle
\end{array}
\]
In particular, no $\MO\langle m \rangle$ can orient a ring spectrum with chromatic support at least 3 at the prime 2. This rules out higher-height analogues of the Spin and String orientations at $p=2$ and also disproves certain conjectures of Hovey \cite[Conjecture 2.1.2]{Hovey} and Hovey--Ravenel \cite{HoveyRavenel} as we explain next.

\begin{rem}
Let $\phi(r)$ denote the degree of the $r$th nonzero homotopy group of $B\mathrm{SO}$. Ravenel's conjecture, recorded in \cite[Conjecture~2.1.2(1)]{Hovey} and restated by Hovey--Ravenel  \cite{HoveyRavenel}, asserts that $\MO\langle\phi(r)\rangle$ has the Bousfield class of $\mathrm{BP}\langle r-1\rangle$ at $p=2$. Hovey--Ravenel proved the corresponding upper bound and showed that equality would follow from the nonvanishing of $K(i)_*\MO\langle\phi(r)\rangle$ for every $0\leq i<r$ \cite[Corollary~5.4]{HoveyRavenel}. Hovey further conjectured the existence of an orientation $\MO\langle\phi(r)\rangle\to \mrm{EO}_{r-1}$  \cite[Conjecture~2.1.2(3)]{Hovey}. \Cref{cor:main_res_3} rules out both predictions for every $r\geq 4$. The first counterexample occurs at $\phi(4)=9$, where $K(3)_*\MO\langle9\rangle=0$.
\end{rem}

\subsubsection{The case $\mrm{char}(L) \neq 2$}
\begin{prop}
    Given $L$ with $\mrm{char}(L)\neq 2$, we have $\str(E_n(L)) = 1$.
\end{prop}
\begin{proof}
    Non-strictness follows from $-1\neq 1 \in \pi_0\mrm{GL}_1(E_n(L))$ and \Cref{prop:etaobs}, while 1-strictness follows from the fact that $[\Sigma^2E_n(L)]$ is 0-strict and \Cref{cor:converse}.
\end{proof}

\begin{rem}
    More generally, if $R$ is $p$-complete and the periodicity of $\Sigma R$ is prime to $p$, then \Cref{prop:multm} shows that $\Sigma R$ is 1-strict. For example, this applies to the Adams summand at an odd prime $p$, namely $L = \KU_p^{h\F_p^\times}$, whose periodicity is $2p-2$. By \Cref{prop:conncov} this also applies to the connective Adams summand $\ell$.
\end{rem}


\subsection{$K$-theory and $\TMF$} In this section we study the strictness of $K$-theory and $\TMF$.

\begin{example}
    Since the chromatic support of $\KU$ is 1 at $p=2$,
 \Cref{cor:supportbound} gives $\str(\KU)\geq 2$. On the other hand, since $\KU$ admits an $\Einf$-orientation from $\MSpin^c$, by \Cref{prop:thomstrict} we have $\str(\KU)\leq 2$.  
\end{example}

In fact, we can completely compute $\pic(\KU)^{2\text{-}\mrm{str}}$, which by \Cref{thm:comparison} agrees with both $\pic(\KU)^{\kstr{\infty}}$ and $\bdd(\pic(\KU))$. 

\begin{prop}
    \label[prop]{lem:bddperiodic}
    We have
    \[
        \pic(\KU)^{\kstr{2}}
        \simeq 
        \bdd(\pic(\KU))
        \simeq 
        \pic(\KU)[0,3] \oplus \prod_p \KU_p[0,2]
        \oplus 
        \bigoplus_{i=0}^\infty \Sigma^{2i+4}(\hat{\Z}/\Z).
    \]
\end{prop}

\begin{proof}
By \cite[Theorem~3.69]{AretzStehouwer}, there is a splitting
\[
    \pic(\KU)\simeq\pic(\KU)[0,3]\oplus\pic(\KU)_{>3}.
\]
Clearly $\bdd(\pic(\KU)[0,3])\simeq \pic(\KU)[0,3]$, so it suffices to determine $\bdd(\pic(\KU)_{>3})$. Consider the arithmetic fracture square
\begin{equation}\label{eqn:pullback}
\begin{tikzcd}
   { \pic(\KU)_{>3} }\arrow[r]\arrow[d]
        & {\prod_p \bigl(\pic(\KU)_{>3}\bigr)_p} \arrow[d] \\
    {(\pic(\KU)_{>3})_\Q} \arrow[r]
        & {\bigl(\prod_p (\pic(\KU)_{>3})_p\bigr)_\Q }
\end{tikzcd}
\end{equation}
Note that applying $(-)^{\kstr{2}}$ preserves this pullback, so it suffices to compute all terms in this diagram. Since $\S[0,2]_\Q \simeq \Q$ the bottom row is unchanged upon applying $(-)^{\kstr{2}}$ and it suffices to compute the upper-right corner.

For every prime $p$, we have an equivalence $(\bsu_{\otimes})_p\simeq(\bsu_{\oplus})_p$ by \cite{adams1976uniqueness}, which we can choose canonically using the Rezk logarithm \cite{rezk2006units}. This gives
\[
    (\pic(\KU)_{>3})_p
    \simeq \Sigma(\bsu_{\otimes})_p
    \simeq \Sigma\tau_{\geq 4}\KU_p.
\]
Apply $\map_{\Sp}(\S[0,2],-)$ to the cofiber sequence
\[
    \KU_p\longrightarrow\tau_{\leq 3}\KU_p
    \longrightarrow\Sigma\tau_{\geq 4}\KU_p.
\]
The first term becomes zero since $\S[0,2]$ is $K(1)$-acyclic while $\KU_p$ is $K(1)$-local. Taking connective covers,
\[
    \tau_{\geq 0}\map(\S[0,2], \tau_{\leq 3}\KU_p)
    \simeq 
    \tau_{\geq 0}\map(\S[0,2], \Sigma \tau_{\geq 4} \KU_p).
\]
Since $\pi_3\KU_p=0$, we have $\tau_{\geq 0}\map_{\Sp}(\S[0,2], \tau_{\leq 3}\KU_p) \simeq \tau_{\geq 0}\map_{\Sp}(\S, \tau_{\leq 3 }\KU_p)\simeq \KU_p[0,2]$. It follows that
\[
    \bigl((\pic(\KU)_{>3})_p\bigr)^{\kstr{2}}\simeq\KU_p[0,2].
\]
Therefore, the result of applying $(-)^{\kstr{2}}$ to \eqref{eqn:pullback} is 
\begin{equation}\label{eqn:pullbackstr}
\begin{tikzcd}
   { (\pic(\KU)_{>3} )}^{\kstr{2}}\arrow[r]\arrow[d]
        & {\prod_p \KU_p[0,2]} \arrow[d] \\
    {(\pic(\KU)_{>3})_\Q} \arrow[r]
        & {\bigl(\prod_p (\pic(\KU)_{>3})_p\bigr)_\Q }
\end{tikzcd}
\end{equation}

We have $(\pic(\KU)_{>3})_\Q \simeq \bigoplus_{i=0}^\infty \Sigma^{2i+5}\Q$ and $\bigl(\prod_p (\pic(\KU)_{>3})_p\bigr)_\Q \simeq \bigoplus_{i=0}^\infty \Sigma^{2i+5} \hat{\Z}\otimes \Q$. It is immediate that the right vertical map in \eqref{eqn:pullbackstr} is null by degree reasons. The bottom rational map is the obvious one, induced by $\Q \hookrightarrow \hat{\Z}\otimes \Q$. This means
\[
    \pic(\KU)^{\kstr{2}}
    \simeq \pic(\KU)[0,3]\oplus\prod_p\KU_p[0,2]
    \oplus\bigoplus_{i\geq0}\Sigma^{2i+4}(\hat{\Z}/\Z),
\]
as claimed.
\end{proof}


For $\KO$, the Spin orientation and \Cref{cor:supportbound} give $\str(\KO)=2$. The splitting of the bottom three Postnikov layers \cite[Theorem~3.65]{AretzStehouwer} and the equivalence $(\mrm{bso}_{\otimes})_p\simeq(\mrm{bso}_{\oplus})_p$ of \cite{adams1976uniqueness} yields the following by a completely analogous analysis.

\begin{prop}
    We have $\str(\KO)=2$, and
    \[
        \pic(\KO)^{\mrm{2}\text{-}\mrm{str}}
        \simeq \bdd(\pic(\KO))
        \simeq 
        \pic(\KO)[0,2] \oplus \prod_p \KO_p[0,1] \oplus \bigoplus_{i=0}^\infty \Sigma^{4i+4}(\hat{\Z}/\Z).
    \]
\end{prop}

As a consequence, we get that $\Sigma^4 \KO \in \mrm{Pic}(\KO)$ admits a strict lifting. 
We next determine the strictness of every suspension of $\KO$.

\begin{lem}
\label[lem]{lem:R}
Let $\rho_n$ denote the permutation representation of $\Sigma_n$ and $\bar{\rho}_n = \rho_n - \R^n$. If $\Sigma^k R$ is strict, then the composite
    \[
        B\Sigma_n \xrightarrow{k\bar\rho_n} \Omega^\infty\ko
        \xrightarrow{\Omega^\infty J} \Omega^\infty\pic(R)
    \]
    is nullhomotopic.
\end{lem}
\begin{proof}
    This is a consequence of the Barratt--Priddy--Quillen theorem, which in particular implies that the action $\Sigma_n \circlearrowright (\Sigma^k R)^{\otimes n}$ is trivial if $\Sigma^k R$ is strict.
\end{proof}

\begin{prop}\label[prop]{prop:ko_min}
For every $k\in\Z$ we have
    \[
       \str([\Sigma^k\KO])=
       \begin{cases}
          0,&k\equiv0\pmod4,\\
          1,&k\equiv2\pmod4,\\
          2,&k\text{ odd}.
       \end{cases}
    \]
\end{prop}
\begin{proof}
Since $\str(\KO)=2$, \Cref{prop:expin} gives a $1$-strict structure on $\Sigma^2\KO$ and a strict structure on $\Sigma^4\KO$, using $d_1^2=d_0^1=2$.

    Conversely, if $\Sigma^k\KO$ is strict, \Cref{lem:R} for $n=2$ implies that $k(\sigma-1)$ is $\KO$-orientable as a $\KO$-class on $BC_2$, where $\sigma$ is the sign representation. Thus its first two Stiefel--Whitney classes must vanish. Writing $x=w_1(\sigma)$, we have
    \[
       w_1=kx,\qquad w_2=\binom{k}{2}x^2,
    \]
    so $4\mid k$. Finally, if $\Sigma^k\KO$ is $1$-strict, \Cref{prop:expin} makes $\Sigma^{2k}\KO$ strict, forcing $2\mid k$. These bounds give all three cases.
\end{proof}

We next turn to the case of $\TMF$.    Analogously, $\str(\TMF) = 3$ by the String orientation \cite{ando2010multiplicative} and \Cref{cor:supportbound}.
Combining this with \Cref{prop:expin}, we find that $\Sigma^{24}\TMF$ is strict since $\exp(\S[1,3]) = 24$. In fact, this is also optimal, as we show next.

\begin{prop}\label[prop]{main_res_4}
For every $k\in\Z$ we have
    \[
        \str([\Sigma^k\TMF])=
        \begin{cases}
            0,&24\mid k,\\
            3,&24\nmid k.
        \end{cases}
    \]
\end{prop}
\begin{proof}
    We have already seen $24 \mid k$ is sufficient for 0-strictness, and that 3-strictness holds for all $k$. To see that there is no intermediate strictness, suppose that $\Sigma^k\TMF$ is 2-strict. Since the unit induces an equivalence $\S[0,2]\simeq\ko[0,2]$, any 2-strict structure produces a factorization
    \[
        f:\ko[0,2]\longrightarrow\pic(\TMF)
    \]
    of $[\Sigma^k\TMF]$. The maps $k\cdot j$ and $f\circ\tau_{\leq2}$ agree after restriction along the unit $u: \S\to\ko$. Their difference therefore factors through $C:=\mrm{cofib}(\S\to\ko)$, giving a diagram
    \[
    \begin{tikzcd}[column sep=large]
        \S \arrow[r]
            & \ko \arrow[rr,"{kJ-f\circ\tau_{\leq2}}"] \arrow[d]
                && {\pic(\TMF)} \\
            & C \arrow[rru,dashed,"g"']
    \end{tikzcd}
    \]

    We claim that $\pi_4 \ko\to\pi_4 C$ is multiplication by 24 up to sign. Indeed, the map $\S \longrightarrow \ko$ is an isomorphism through degree 2 and $\pi_3 \ko=0$, so $C$ is $3$-connected. Hurewicz, the Atiyah--Bott--Shapiro orientation, and the Thom isomorphism give
    \[
    \pi_4 C 
    \cong H_4(C;\mathbb Z)
    \cong H_4(\ko;\mathbb Z)
    \cong H_4(B\mathrm{Spin};\mathbb Z)\cong\mathbb Z.
    \]
    The cofiber sequence then identifies the cokernel of $\pi_4 \ko\to\pi_4C$ with $\pi_3 \mathbb S=\mathbb Z/24$.

    Now take a generator $\alpha \in \pi_4\ko$, which maps to $24 x\in \pi_4 C$ for a generator $x\in\pi_4C$. Since $\tau_{\leq2}$ kills $\alpha$ and $\pi_4\pic(\TMF)\cong\pi_3\TMF\cong\Z/24$ is generated by $j(\alpha)$ (which is $\nu$ up to a sign), we get
    \[
        kj(\alpha)=(kj-f\circ\tau_{\leq2})_*(\alpha)
        =g_*(24x)=0.
    \]
    Thus $24\mid k$, as required.

\end{proof}

The same result holds for suspension classes in the Picard groups of $\mrm{tmf}$ and $\mrm{Tmf}$: the String orientation of $\mrm{tmf}$ supplies the upper bounds of strictness, and $\mrm{tmf}\to\mrm{Tmf}\to\TMF$ gives the lower bounds.

\begin{rem}
By \cite{mathew2016picard}, the Picard group of $\mrm{Tmf}$ is $\Z\oplus \Z/24$. The $\Z$-factor is generated by $\Sigma \mrm{Tmf}$ and the $\Z/24$-factor is generated by $\Sigma^{24}[J]$, where $[J]$ is obtained by gluing the structure sheaves of $\eu{M}_\mrm{ell}[\Delta^{-1}]$ and $\eu{M}_{\mrm{ell}}[c_4^{-1}]$ using $j$. It turns out that the generator $\Sigma^{24}[J]$ also admits a strict lifting, hence 
\[
    \mrm{im}(\pi_0\pic(\mrm{Tmf})^{\kstr{0}} \longrightarrow \pi_0\pic(\mrm{Tmf})) = 24\Z \oplus \Z/24.
\]

Indeed, using the pullback squares and the natural map between them
\[
\begin{tikzcd}
    {\pic(\mrm{Tmf})} \arrow[r]\arrow[d]
        & {\pic(\TMF)}\arrow[d]\\
    {\pic(\KO [\![ q  ]\!]})\arrow[r]
        & {\pic(\KO \lp q \rp)}
\end{tikzcd}
,\qquad 
\begin{tikzcd}
    {\pic(\mrm{Tmf})} \arrow[r] \arrow[d]
        & {\pic(\mrm{TMF})} \arrow[d] \\
    {\pic(\mrm{Tmf}[c_4^{-1}])} \arrow[r]
        & {\pic(\mrm{TMF}[c_4^{-1}])}
\end{tikzcd}
\]
we get a map of fiber sequences in connective spectra
\[
\begin{tikzcd}
    {\gl_1\mrm{Tmf}[c_4^{-1}] \oplus \gl_1\TMF }
    \arrow[r]\arrow[d]
        & {\gl_1 \TMF[c_4^{-1}]} \arrow[r]\arrow[d]
            & {\pic(\mrm{Tmf})}\arrow[d, equals]\\
    {\gl_1 \KO[\![q]\!] \oplus \gl_1 \TMF }\arrow[r] 
        & {\gl_1 \KO \lp q\rp} \arrow[r]
            & {\pic(\mrm{Tmf})}. 
\end{tikzcd}
\]
Since $q^{-1}$ and $j$ in $\pi_0\gl_1\KO\lp q \rp \cong \Z\lp q \rp^\times$ differ by an element $1+qf(q) \in \Z[\![q]\!]^{\times}$, which lies in the image of the first map above, they have the same image in $\pi_0\pic(\mrm{Tmf})$.  But note also that this is the image of $j \in \pi_0(\mrm{gl}_1 \mrm{TMF}[c_4^{-1}])$, which is $[J]$. Since $q^{-1}$ is strict, we see that $[J]$ is strict, and hence so is $\Sigma^{24}[J]$.
\end{rem}

\begin{rem}
It remains to compute the spectrum $\bdd(\pic(\TMF))\simeq\pic(\TMF)^{\kstr{3}}$ explicitly. By the universal property of $\bdd(-)$, the String orientation induces a canonical map
\[
    \ko[0,4]
    \longrightarrow
    \bdd(\pic(\TMF)).
\]
It would be interesting to determine the fiber of this map.
\end{rem}


\section{Non-affine examples: Picard elements in elliptic cohomology}\label{sec:tmf_partial_strictness}

In this section we investigate the partial strictness of Picard elements over the elliptic moduli spaces $\eu{M}_G$ of Gepner--Meier \cite{gepner2023equivariant, GM2}. 

The basic case is that of $\eu{M}_{\U(1)} \simeq \Eor$, namely Lurie's universal oriented elliptic curve. We show that the line bundle\footnote{This is also the derived Looijenga line bundle $\eu{L}_{(1)}$ in \cite{gukov2025new}.} 
\[
    \Theta_{\U(1)}:=\Sigma^{-2}\eu{O}(e) \in \mrm{Pic}(\Eor)
\]
is not 0-strict but canonically 1-strict. 

\subsection{Obstruction to $0$-strictness}

Write $V_{\U(1)}$ for the defining representation of $\U(1)$, and $\C$ for the trivial representation. Recall that $\Theta_{\U(1)} \in \Pic(\Eor)$ is given by applying dualized $\U(1)$-equivariant elliptic cohomology \cite[Proposition 9.2]{gepner2023equivariant}
\[
    \eu{E}ll_{\U(1)}^\bullet(-^\vee)
    :
    \mrm{Sp}_{\U(1)}^\omega \longrightarrow \mrm{QCoh}(\Eor)
\]
to the $\U(1)$-representation sphere $S^{V_{\U(1)}-\C}=(S^{\C-V_{\U(1)}})^{\vee}$. In particular, it is given by the composite
\begin{equation}\label{eq:j_Eor}
  \S\oto{V_{\U(1)}-\C}\ku^{\U(1)}\xlongrightarrow{J}\pic\left(\mrm{Sp}_{\U(1)}^\omega\right) \oto{\eu{E}ll_{\U(1)}^\bullet(-^\vee)} \pic\left(\mrm{QCoh}(\Eor)\right)
\end{equation}

where $J$ is the $J$-homomorphism, sending a vector space to its stable 1-point compactification. We will write $J_{\Eor}$ for the composite of the last two maps. The goal of this subsection is to show the following:

\begin{prop}
\label[prop]{thm:nonstrict}
\label[prop]{prop:theta-nonstrict}
    The line bundle $\Theta_{\U(1)}$ does not admit a strict structure.
\end{prop}


The spectral elliptic curve $\eu{E}^\mrm{or}$ comes with a \emph{pre-orientation} \cite{gepner2023equivariant}
    $
        B\U(1)\otimes \mrm{pt}
        \longrightarrow 
        \eu{E}^\mrm{or}
    $
    in the $\infty$-topos $\mrm{Shv}(\eu{M}^\mrm{or}_\mrm{ell})$. Upon taking quasi-coherent sheaves, this yields a symmetric monoidal $\TMF$-linear map 
    \[
        \mrm{QCoh}(\Eor) 
        \longrightarrow
        \mrm{Fun}(B\U(1), \mrm{QCoh}(\eu{M}_\mrm{ell}^\mrm{or}))
        \mathrel{\xrightarrow{\simeq}} 
        \mrm{Fun}(B\U(1), \mrm{Mod}_{\TMF})
    \]
    where the last identification uses the affineness theorem of \cite{mathew2015affineness}.

\begin{lem}
    Write $i:S^2\to B\U(1)$ for the bottom cell. The homotopy class of the restriction of the element $\Theta_{\U(1)}$ along 
    \[
        \mrm{Pic}(\Eor)\longrightarrow
        \mrm{Pic}(\TMF)^{B\U(1)} \xlongrightarrow{i^*} \mrm{Pic}(\TMF)^{S^2}
    \]
    is given by $\eta$.
\end{lem}
\begin{proof}
     The image of $\Theta_{\U(1)}$ in the middle term of the displayed diagram is given by the $\TMF$-linear representation sphere $\TMF\otimes S^{V_{\U(1)}-\C}$ with its $\U(1)$-action. Thus the result follows immediately from the fact that $V_{\U(1)}-\C$ restricts to the virtual vector bundle $L-1$ on $S^2\simeq \mathbb{CP}^1$ corresponding to the non-zero element in $\pi_2 \mrm{BO}$, and the $J$-homomorphism induces $\pi_2(\mrm{BO}) \cong \pi_1\S$.
\end{proof}

Consider the following diagram, where the vertical maps to the last row are induced by restriction along the bottom cell $S^2\longrightarrow B\U(1)$:
    \begin{equation}\label{eq:diagrampic}
    \begin{tikzcd}[row sep = large]
            &\pi_0\pic(\Eor) \arrow[d] \arrow[r, leftarrow]
                & \pi_0\pic(\Eor)^{\text{0-str}} \arrow[d]\\
        \mrm{RO}(\U(1)) \arrow[d]\arrow[r] \arrow[ru] 
            &\pi_0\Map(B\U(1),\pic(\TMF)) \arrow[d] 
                &\pi_0\Map(B\U(1), \pic( \TMF)^{\text{0-str}})\arrow[d]\arrow[l] \\
       \pi_2 \mrm{BO} \arrow[r] 
            &\pi_2 \pic(\TMF)
                &\pi_2 \pic(\TMF)^{\text{0-str}}\arrow[l] \\
    \end{tikzcd}
    \end{equation}
It follows that the image of $\Theta_{\U(1)}\in \pi_0\pic(\Eor)$ in $\pi_2\pic(\TMF)$ is given by $\eta\in\pi_2 \pic (\TMF) \cong \pi_1\TMF$. Thus, \Cref{thm:nonstrict} follows from the next statement:

\begin{prop}
\label[prop]{prop:eta-nonstrict}
    The element $\eta\in\pi_1\mrm{GL}_1\TMF$ does not admit a strict structure.
\end{prop}
\begin{proof}
    Evaluating at a supersingular elliptic curve produces a map of $\Einf$-rings $\TMF\longrightarrow \EO$, where $\EO$ is the fixed point spectrum for the action of $-1\in\G_2$ on a Morava $E$-theory of height 2 over an algebraically closed field $L$ of characteristic 2. Thus the proposition follows from the next proposition.
\end{proof}


\begin{prop}
    The element $\eta\in\pi_1\GL_1(\EO)$ does not admit a strict structure.
\end{prop}
\begin{proof}
    By \cite[Theorem 8.17]{nullstel}, we have $\Gm(E_2(L)) \simeq L^\times \oplus \Sigma^3 \Z_2$ and in particular $\pi_1\Gm(E_2(L)) = \pi_2\Gm(E_2(L)) = 0$. Since $\Gm(-)$ commutes with limits valued in connective spectra, the homotopy fixed point spectral sequence 
    \[
        E_2^{s,t} = H^s(C_2; \pi_t \mathbb{G}_m(E_2(L)))
        \Longrightarrow
        \pi_{t-s}\Gm(E_2(L))^{hC_2}
    \]
    has abutment in nonnegative degrees $\pi_{t-s}\Gm(E_2(L)^{hC_2})$, which
    shows that any element in $\pi_1\Gm(E_2(L)^{hC_2})$ has filtration degree at least 2.

    On the other hand, consider the following map of $C_2$-equivariant pointed spaces
    \[
        \Omega^\infty\Gm(E_2(L))
        \longrightarrow
        \mathrm{GL}_1(E_2(L))
        \xrightarrow{u\mapsto u-1}
        \Omega^\infty E_2(L),
    \]
    By naturality of the skeletal filtration on homotopy fixed points, the induced map on $\pi_*$ preserves filtrations in their respective descent spectral sequences. 

    By \cite[Theorem 7.5]{HahnShi}, the element $\eta \in \pi_1 E_2^{hC_2}$ is detected by $\bar{u}_1\bar{u}a_\sigma \in H^1(C_2;\pi_2E_2(L))$ which lies in filtration degree 1. This means that $\eta$ cannot lie in the image of the above map and therefore admits no strict structure.

\end{proof}


\subsection{1-strictness of $\Theta_{\U(1)}$}

In this section we prove the 1-strictness of $\Theta_{\U(1)}$. The proof relies on results in the forthcoming work \cite{MeierDuals} on genuine $\SU(n)$-equivariant $\mrm{TMF}$, and the proof strategy is inspired by that work as well. We begin with some reductions.







Write $V_{\U(1)}$ and $V_{\SU(n)}$ for the defining representations of $\U(1)$ and $\SU(n)$ respectively. Recall that $J_{\Eor}$ denotes the composite of the last two maps of \eqref{eq:j_Eor}. Our goal is to produce a factorization as represented by the dashed arrow in the following diagram
\begin{equation}
\label{eq:1str}
    \begin{tikzcd}
        \S \arrow[r, "V_{\U(1)}-\C"] \arrow[d]
            & \ku^{\U(1)} \arrow[r, "J_{\Eor}"]
                & {\pic(\Eor)}\\
        \S[0,1]\arrow[rru, dashed]
    \end{tikzcd}.
\end{equation}
We will instead produce something stronger. First, observe that the left horizontal map factors canonically through the unit map $\S\to\ku$. This, in turn, factors through the complexification map $\ko\to\ku$. Thus the solid part of the previous diagram expands to the diagram below, and to construct a dashed arrow as above it suffices to construct a dashed arrow as below: 
\begin{equation}
\label{eq:1str_big}
    \begin{tikzcd}[row sep = large, column sep = huge]
                & \mrm{bso} \arrow[d] \arrow[r]
                    & \mrm{bsu} \arrow[d]\arrow[rrd,""]\\
        \S \arrow[r]\arrow[d]
            & \ko \arrow[r, "(-)_\C"] \arrow[d]
                & \ku \arrow[r, "(-)\otimes (V_{\U(1)}-\C)"]\arrow[d]
                    & \ku^{\U(1)} \arrow[r,"J_{\Eor}"] 
                        & {\pic(\Eor)}\\
        \S[0,1] \arrow[r, equals]
            & \ko[0,1] \arrow[r]
                & \ku[0,2]\arrow[rru, dashed]
    \end{tikzcd}.
\end{equation}

The vertical composites are cofiber sequences---thus it suffices to produce a nullhomotopy of the composite map $\mrm{bsu} \longrightarrow \pic(\Eor)$, which we shall denote by $\eu{L}$. To produce this nullhomotopy, our next step is to replace the source $\bsu$ by an \emph{unstable} and \emph{genuine}-equivariant analog, where the factorization problem is much more restricted by work of Meier.

To that end, write $\ksu$ for the group completion of $\coprod_n B\mrm{SU}(2n)$ under direct sum. There is a commutative diagram

\[
\begin{tikzcd}
    \bsu \arrow[d]\arrow[r, equals] & \bsu \arrow[d]\arrow[rd, "\eu{L}"]\\
       \ksu \arrow[d] \arrow[r]\arrow[rd, phantom, "\lrcorner", very near start]& \ku \arrow[d]\arrow[r]& {\pic(\Eor)}\\
      2\Z \arrow[r] &\ku[0,2]
\end{tikzcd}.
\]

 Thus, our desired nullhomotopy of $\eu{L}$ is equivalent to a factorization of $\ksu\longrightarrow \pic(\Eor)$ along $\ksu\to 2\Z$. Finally, by the group completion adjunction, this factorization is equivalent to a factorization in $\Einf$ spaces

\begin{equation}\label{eq:factor}
    \begin{tikzcd}
        \coprod_n B\mrm{SU}(2n) \arrow[r, "\eu{L}"]\arrow[d]
            & \Pic(\Eor) \\
        2\mathbb{N} \arrow[ru, dashed]
    \end{tikzcd}.
\end{equation}
The map $\eu{L}$ sends a basepoint of each component $B\mrm{SU}(2n)$ to the invertible sheaf (on $\Eor$) with $\SU(2n)$-action
\[
    \eu{L}_{n}:=
    \eu{E}ll_{\U(1)}^\bullet(S^{-V_{\mrm{SU}(2n)}(V_{\U(1)} - \C)}).
\]


Next we will use the fact that the $J$-homomorphism comes from manifolds with $\mrm{SU}(2n)$ action (as opposed to mere homotopy types with group action) replace the spaces $B\mrm{SU}(2n)$ by orbispaces $\mathbf{B}\mrm{SU}(2n)$, and then use $\mrm{TMF}$-linearity to basechange to the spectral stack $\eu{M}_{\mrm{SU}(2n)}$ over $\eu{M}_{\mathrm{ell}}^{\mathrm{or}}$ as in \cite{gepner2023equivariant}.

In what follows, all stacks and maps of stacks are over the base $\eu{M}_{\mathrm{ell}}^{\mathrm{or}}$. All products of stacks and all relative Picard objects $\mathbf{Pic}$ are taken over this base. We write
\[
    \eu{M} :=\coprod_{n\geq0}\MSU{2n},\qquad q:\eu{M}\longrightarrow\underline{2\N}.
\]

Here $\MSU{0}$ is defined to be the base $\mell$ (corresponding to $\mathbf{B}\SU(0):=*$), and $q$ sends $\MSU{2n}$ to $2n$. We use the coherent direct-sum structure on the component of $\eu{M}$ labeled by $n>0$ supplied by the orbispace construction from $\coprod_{n\geq1}\mathbf{B}\mrm{SU}(2n)$ (cf. \cite[Theorem~3.14]{DLT26}, \cite[\textsection 11]{GLP26}). 

Consider the extension problem in commutative monoid stacks over $\eu{M}_{\mathrm{ell}}^{\mathrm{or}}$:

\begin{equation}\label{eq:factor_genuine}
    \begin{tikzcd}
        \eu{M} \arrow[r, "\Tilde{\eu{L}}"]\arrow[d,"q"]
            & \mathbf{Pic}(\Eor) \\
        \underline{2\N} \arrow[ru, dashed]
    \end{tikzcd}.
\end{equation}

The map $\Tilde{\eu{L}}$ on each component $\eu{M}_{\mrm{SU}(2n)}$ classifies the invertible sheaf on $\eu{M}_{\mrm{SU}(2n)}\times \Eor$ given by
\[
    \eu{E}ll_{\U(1)\times\SU(2n)}^\bullet(S^{-V_{\mrm{SU}(2n)}(V_{\U(1)} - \C)}).
\]

This is a genuine equivariant refinement of the extension problem (\ref{eq:factor})---the latter is obtained by restriction along the map of orbispaces $\coprod_{n}B\mrm{SU}(2n)\to\coprod_{n}\mathbf{B}\mrm{SU}(2n)$.


We now come to the key geometric input: 

\begin{thm}[\cite{MeierDuals}]\label[thm]{thm:pic}
Let $X$ be a spectral stack over $\mell$ and write $\pi:\MSU{n}\times X\to X$ for the projection. If $n\geq 2$ and $X$ is connected, there is a natural equivalence of Picard $\Einf$-spaces
\[
    \Pic(\MSU{n}\times X)\simeq\Z\oplus\Pic(X)
\]
such that the projection to the $\Z$ summand coincides with the relative degree map. Moreover, the inclusion of $0\times \Pic(X)$ coincides with pullback along the projection $\pi$. 
\end{thm}

\begin{defn}\label[defn]{def:zero}
The space $\Map^{0}(\eu{M},\Pice)$ is the full subspace of maps whose restriction to every $\MSU{2n}$ with $n\geq1$ has relative degree zero. The condition on the formal component $\MSU{0}$ is vacuous. Define
\[
    \Map_{\Einf}^{0}(\eu{M},\Pice):=\Map_{\Einf}(\eu{M},\Pice)\mathop{\times}_{\Map(\eu{M},\Pice)}\Map^{0}(\eu{M},\Pice).
\]
\end{defn}

Note that by definition it suffices to check this in $\mrm{Map}(\eu{M},\Pice)$, after forgetting the $\Einf$-structure, and thus we reduce to checking that on each $\mrm{Map}(\eu{M}_{\mrm{SU}(2n)}, \Pice) \simeq \Z \oplus \Pic(\E)$ the $\Z$-component of the line vanishes.

\begin{lem}
    The $\Einf$-map $\Tilde{\eu{L}} : \eu{M} \to \mathbf{Pic}(\E)$ is contained in $\Map_{\Einf}^{0}(\eu{M},\Pice).$
\end{lem}
\begin{proof}

Let $e: \mell \longrightarrow \E$ be the identity section. The naturality of the splitting in \Cref{thm:pic} furnishes a commutative square for any $n\geq 1$:
\begin{equation}\label{eq:pic_su}
    \begin{tikzcd}
        \Pic(\eu{M}_{\mrm{SU}(2n)} \times \E) \arrow[r, "\simeq "]\arrow[d, "e^*"]
            & \Z \oplus \Pic(\E) \arrow[d, "{(\mrm{id}_\Z, e^*)}"]\\
        \Pic(\eu{M}_{\mrm{SU}(2n)}) \arrow[r, "\simeq "]
            & \Z \oplus \Pic(\mell) \\
    \end{tikzcd}
\end{equation}
But on the component $\Pic(\eu{M}_{\mrm{SU}(2n)} \times \E)$ the line bundle is associated to the representation $V_{\mrm{SU}(2n)} \otimes (V_{\U(1)} - \C)$, which, after restriction along $e$, becomes the zero representation of $\mrm{SU}(2n)$, and hence its image in $\Pic(\eu{M}_{\mrm{SU}(2n)}) \simeq \Z\oplus \Pic(\mell)$ is 0. By the diagram (\ref{eq:pic_su}) this proves the lemma.
\end{proof}

Given the previous lemma, our extension problem \eqref{eq:factor_genuine} is completely and canonically resolved by the following theorem.

\begin{thm}\label[thm]{thm:main}
Pullback along $q$ induces an equivalence
\begin{equation}\label{eq:main}
    q^*:\Map_{\Einf}(\underline{2\N},\Pice)\xrightarrow{\simeq}\Map_{\Einf}^{0}(\eu{M},\Pice).
\end{equation}
\end{thm}

We now embark on a proof of this result.
\par\emph{A formula for \texorpdfstring{$\Einf$}{E-infinity}-mapping spaces}\par

Let $\Fin_*$ denote the category of finite pointed sets and pointed maps. A commutative monoid object in a category with finite products is a functor on $\Fin_*$ satisfying the \emph{Segal condition}: its value on $I_+$ is identified with the product of its singleton values by the pointed projections. Commutative monoid objects form a full subcategory of the functor category, and their mapping spaces are consequently spaces of natural transformations between these diagrams, see \cite[2.4.2]{HA}.

For a 1-category $K$, recall that the \emph{twisted arrow category} $\Tw(K)$ has as objects the arrows $f:i\to j$. A morphism from $f:i\to j$ to $g:i'\to j'$ is a pair
\[
    u:i'\to i,\qquad v:j\to j'
\]
such that  $g=v f u$.
Applying \cite[Proposition 5.1]{gepner2017lax}, we obtain the following formula for mapping spaces.

\begin{lem}[Gepner--Haugseng--Nikolaus]\label[lem]{lem:end}
Given $F,G:K\to\mathcal C$ we have
\[
    \Map_{\Fun(K,\mathcal C)}(F,G)\simeq\lim_{(i\to j)\in\Tw(K)}\Map_{\mathcal C}(F(i),G(j)).
\]
\end{lem}

Applying \Cref{lem:end} to the mapping space in question gives
\begin{equation}\label{eq:monoid_end}
    \Map_{\Einf}(\eu{M},\Pice)\simeq\lim_{\alpha:I_+\to J_+\;\in\Tw(\Fin_*)}\Map(\eu{M}^I,\Pice^J),
\end{equation}
and the analogous formula with $\eu{M}$ replaced by $\underline{2\N}$. Because $q$ is an $\Einf$-map, the pullback maps \eqref{eq:power_monos} form a natural transformation of the diagrams in these limit formulas.

\subsubsection{Computation on finite products}

\begin{lem}\label[lem]{lem:products}
For every finite tuple $n_1,\ldots,n_r\geq0$ and connected stack $X$, pullback along the projection map
\[
    \Pic(X)\longrightarrow\Pic\left(X\times\prod_{i=1}^{r}\MSU{2n_i}\right)
\]
is a monomorphism\footnote{A map of spaces is a \emph{monomorphism} if each of its fibers is either empty or contractible.}. In particular, this holds for $X=\E$.
\end{lem}
\begin{proof}

    By \Cref{thm:pic}, pullback along the projection map
\[
    \Pic(X)\oto{\pi^*}\Pic(\MSU{2n}\times X)
\]
is a monomorphism for all $n\geq 0$ and every $X$ to which the theorem applies. Induction immediately gives the desired result.
\end{proof}

For a finite set $I$, the stack $\eu{M}^I$ decomposes as
\[
    \eu{M}^I\simeq\coprod_{(n_i)\in\N^I}\prod_{i\in I}\MSU{2n_i}.
\]
By the defining property of the relative Picard object, we obtain
\begin{equation}\label{eq:powers}
    \begin{aligned}
        \Map\bigl((\underline{2\N})^I,\Pice^J\bigr)&\simeq\prod_{(n_i)\in\N^I}\Pic(\E)^J,\\
        \Map\bigl(\eu{M}^I,\Pice^J\bigr)&\simeq\prod_{(n_i)\in\N^I}\Pic\left(\E\times\prod_{i\in I}\MSU{2n_i}\right)^J.
    \end{aligned}
\end{equation}
Under the equivalences \eqref{eq:powers}, precomposition with $q^I$ is the product of the projection pullbacks.

\begin{cor}\label[cor]{cor:power_monos}
For all finite sets $I,J$, the map
\begin{equation}\label{eq:power_monos}
    (q^I)^*:\Map\bigl((\underline{2\N})^I,\Pice^J\bigr)\longrightarrow\Map\bigl(\eu{M}^I,\Pice^J\bigr)
\end{equation}
is a monomorphism. Moreover, for $I=J=\{1\}$, its image is exactly $\Map^0(\eu{M},\Pice)$, so
\begin{equation}\label{eq:underlying_descent}
    \Map(\underline{2\N},\Pice)\xrightarrow{\simeq}\Map^0(\eu{M},\Pice).
\end{equation}
\end{cor}
\begin{proof}
That \eqref{eq:power_monos} is a monomorphism follows from \eqref{eq:powers} and \Cref{lem:products}. 

When  $I = J = \{1\}$ are singletons,  the map in question is
\[
\prod_{n\geq 0}\Pic(\E)
\longrightarrow
\prod_{n\geq 0}
\Pic(\eu{M}_{\SU(2n)}\times\E)
\]
and \Cref{thm:pic} identifies the image on the component labeled by $n$ with $n>0$ with the corresponding subspace of degree-zero elements, while on the component at $n=0$, $q$ is the identity map. This proves \eqref{eq:underlying_descent}.
\end{proof}

Fix an $\Einf$-map $f:\eu{M}\to\Pice$. For a pointed map $\alpha:I_+\to J_+$, let 
\[
    f_\alpha\in\Map(\eu{M}^I,\Pice^J)
\]
be the image of $f$ under the projection from the limit in \eqref{eq:monoid_end} to the mapping space indexed by $\alpha$.  The pullback map
\[
    q^*:\Map_{\Einf}(\underline{2\N},\Pice)\longrightarrow\Map_{\Einf}(\eu{M},\Pice)
\]
satisfies
\begin{equation}\label{eq:fiber_formula}
    \fib_f(q^*)\simeq\lim_{\alpha:I_+\to J_+\;\in\Tw(\Fin_*)}\fib_{f_\alpha}\left((q^I)^*\right).
\end{equation}
In our situation, \Cref{cor:power_monos} says that each of these fibers is empty or contractible. If one is empty, the limit is empty; if all are contractible, the diagram is equivalent to the terminal diagram and its limit is contractible. Thus the left side of \eqref{eq:fiber_formula} is always empty or contractible.

\par\emph{Proof of the main theorem}\par

\begin{proof}[Proof of \Cref{thm:main}]
Fix an $\Einf$-map $f:\eu{M}\to\Pice$. We consider the map
\[
    q^*:\Map_{\Einf}(\underline{2\N},\Pice)\longrightarrow\Map_{\Einf}(\eu{M},\Pice),
\]
and aim to show that its fiber over $f$ is given by 
\begin{equation}\label{eq:fiber_dichotomy}
    \fib_f(q^*)\simeq\begin{cases}
        *,&\text{$f$ belongs to $\Map^0_{\Einf}(\eu{M},\Pice)$,}\\
        \varnothing,&\text{otherwise.}
    \end{cases}
\end{equation}

First we consider the second case: For any $\Einf$-map $F:\underline{2\N}\to\Pice$, its pullback to the component $\MSU{2n}$ with $n\geq1$ is the line
\[
    \operatorname{pr}_{\E}^{*}F(2n)\quad\text{on}\quad\E\times\MSU{2n},
\]
which has relative degree zero. Thus, if $f$ has nonzero degree on any component of $\eu{M}$ labeled by $n>0$, an equivalence $q^*F\simeq f$ is impossible. This proves the second case of \eqref{eq:fiber_dichotomy}.

Now we consider the former case: Suppose $f$ has degree 0 on every component of $\eu{M}$ labeled by $n>0$. By \eqref{eq:underlying_descent}, we can choose an ordinary map of stacks
\[
    h:\underline{2\N}\longrightarrow\Pice
\]
and an equivalence $f\simeq hq$. Note that at this stage $h$ is not assumed to have an $\Einf$-structure. For each finite set $I$, let $f_I:\eu{M}^I\to\Pice^I$ be the component of the natural transformation at $I_+$. 
The Segal condition then  gives
\begin{equation}\label{eq:segal_unary}
    f_I\simeq(f)^I\simeq h^I q^I.
\end{equation}

For any pointed map $\alpha:I_+\to J_+$, the map $f_\alpha: \eu{M}^I \to \mathbf{Pic}(\Eor)^J$ is represented by
\[
    \eu{M}^I\xlongrightarrow{f_I}\Pice^I\xlongrightarrow{\alpha_*}\Pice^J.
\]
By \eqref{eq:segal_unary}, it is also the pullback along $q^I$ of
\begin{equation}\label{individual_lift}
    (\underline{2\N})^I\xlongrightarrow{h^I}\Pice^I\xlongrightarrow{\alpha_*}\Pice^J.
\end{equation}
Thus every fiber $\fib_{f_\alpha}((q^I)^*)$ in \eqref{eq:fiber_formula} is nonempty. \Cref{cor:power_monos} says that $(q^I)^*$ is a monomorphism, so every such nonempty fiber is contractible. Equation~\eqref{eq:fiber_formula} now gives
\[
    \fib_f(q^*)\simeq\lim_{\alpha:I_+\to J_+\;\in\Tw(\Fin_*)}\fib_{f_\alpha}\bigl((q^I)^*\bigr)\simeq *
\]
since each term in the limit is contractible.
This proves the first case of \eqref{eq:fiber_dichotomy} and hence concludes the proof.

\end{proof}
Thus we have achieved the aim of this subsection and proved the following.

\begin{thm}\label[thm]{thm:main_1_strict_theta}
    The Picard element $\Theta_{\U(1)}\in\pic(\Eor)$ admits a canonical 1-strict structure.
\end{thm}
We record the following corollary of \Cref{thm:main} for use in the next subsection.
\begin{cor}\label[cor]{cor_jacobi_nullhomotopy}
    The composite
    \[\ku\longrightarrow\ku^{\U(1)}\xlongrightarrow{J_{\Eor}}\pic(\Eor)\]
    is canonically null after restriction along $\bsu\to\ku$.
\end{cor}
\begin{proof}

    The solution of the factorization problem \eqref{eq:factor_genuine} provided by \Cref{thm:main} provides a solution to the factorization problem \ref{eq:1str_big}.

\end{proof}

\subsection{An $\Einf$ topological Jacobi orientation} In this subsection, we use \Cref{cor_jacobi_nullhomotopy} to prove \Cref{thm_jacobi_or_intro}, which we record below for convenience:

\begin{thm}\label[thm]{thm_jacobi_or}
    There is a canonical $\Einf$ Jacobi orientation
    \[
        \mrm{MSU}\to \mrm{TJF}_\infty.
    \]
   Moreover, this map admits a canonical unstable refinement---there is a map of graded $\Einf$-ring spectra
    \[\bigoplus_{n\geq0}\Sigma^{-4n}\mrm{MTSU}(2n)\to\bigoplus_{n\geq0}\Sigma^{-4n}\TJF_{2n}.
    \]
    which, suitably localized, recovers the former map in grading 0.
\end{thm}

\begin{proof}

By \Cref{thm:main}, diagram~\eqref{eq:factor} refines to a commutative diagram of $\Einf$-spaces

\begin{equation}\label{eq:factor_jacobi}
    \begin{tikzcd}[column sep=large]
       {\coprod_{n\geq0}B\SU(2n)}\arrow[rr,"\eu L"]\arrow[d,"{\mrm{rank}}"']&&{\Pic(\Eor)}\\
       {2\N}\arrow[rru,"{2n\mapsto\Theta_{\U(1)}^{\otimes 2n}}"']
    \end{tikzcd},
\end{equation}
where $\eu{L}$ sends an $\SU(2n)$-representation $V$ to the Picard element
\[\eu{E}ll_{\U(1)}^\bullet(S^{-V\otimes(V_{\U(1)} - \C)}).\]
Next, observe that the Euler map
\[  
    S^0 \oto{\alpha} S^{V\otimes V_{\U(1)}}
\]

induces a natural transformation of symmetric monoidal functors from $\coprod_n B\mrm{SU}(2n)$ to $\mrm{Perf}(\Eor)$ 

\[\begin{tikzcd}
        V\arrow[r, maps to]\arrow[dr, maps to]
           &  \eu{E}ll_{\U(1)}^\bullet(S^{V})=j_\Eor(-V)=-j_\Eor(V)\arrow[d, "(\alpha^\vee)^*"] \\
       & \eu{E}ll_{\U(1)}^\bullet(S^{-V\otimes(V_{\U(1)} - \C)})=\eu{L}(V)
    \end{tikzcd}.
    \]
    Moreover, the top horizontal functor $-j_\Eor$ factors as 
    \[\coprod_n B\mrm{SU}(2n)\oto{-j_\S}\Pic(\mathbb{S})\to  \Pic(\Eor)\]
    where the first map is (the negative of) the classical (unstable) $J$-homomorphism and the second map is induced by the canonical unit map $\Perf(\S)\to\Perf(\E)$. 
    Naturality and lax symmetric monoidality of the Thom construction and global sections\footnote{This step converts a Thom object in $\mrm{QCoh}(\Eor)$ to a Thom object in spectra.} thus give a sequence of $\Einf$-ring maps
    \[\mrm{Thom}(-j_\S)\oto{\mrm{Thom}((\alpha^\vee)^*)}\mrm{Thom}(\eu{L)}\to\mrm{Thom}(n\mapsto\Theta^n).\]
    The Thom spectrum of $-j_\S$ is
    \[\mrm{Thom}(-j_\S)=\bigoplus_{n\geq0}\Sigma^{-4n}\mrm{MTSU}(2n),\]
    while the Thom spectrum of $n\mapsto\Theta^n$ is
    \[\mrm{Thom}(n\mapsto\Theta^n)=\bigoplus_{n\geq0}\Sigma^{-4n}\TJF_{2n}.\]
    Thus we have produced an $\Einf$-ring map
    \[\bigoplus_{n\geq0}\Sigma^{-4n}\mrm{MTSU}(2n)\to\bigoplus_{n\geq0}\Sigma^{-4n}\TJF_{2n}.\]
In fact, we can perform the previous steps in a $\Z$-graded setting, grading the spaces $\coprod_{n\geq 0} B\mrm{SU}(2n)$ and $2\N$ by putting the connected component labeled by $2n$ in degree $n$. Then the above map becomes one of graded $\Einf$-rings, with grading labeled by the summation index.
Let $u:\S^{-4}\to \Sigma^{-4}\mrm{MTSU}(2)$ be the class in grading 1 in the source corresponding to $\pt\to B\SU(2)$. By construction, its image under the previous display is the Euler class of $V_{\U(1)}^{\oplus 2}$. Multiplication by this Euler class is the square of the map in \cite[Equation 4.58]{lin2024topological} $\mrm{stab}^2:\TJF_{2n}\to\TJF_{2n+2}$ whose telescope defines $\mrm{TJF}_\infty$. Thus, inverting $u$ in the source and its image in the target gives a map of graded $\Einf$-rings

\begin{equation}\label{eq:jacobi}
    \bigoplus_{n\in \Z} \Sigma^{-4n}\mrm{MTSU} \longrightarrow  \bigoplus_{n \in \Z} \Sigma^{-4n}\mrm{TJF}_\infty.
\end{equation}
Extracting the degree-zero piece gives our desired $\Einf$-map $\mrm{MSU} \simeq \mrm{MTSU} \longrightarrow \mrm{TJF}_\infty$.
\end{proof}

\begin{rem}

    Unlike \cite{AFG} and \cite{lin2024topological}, our construction is canonical and does not require a prior choice of a $\sigma$-orientation. It is natural to conjecture that, for a suitable choice of equivariant $\sigma$-orientation, the underlying homotopy ring map of our construction agrees with the construction in \cite{lin2024topological}.

\end{rem}

\begin{rem}

    There is a more economical argument which produces just the first map in the theorem: by \Cref{cor_jacobi_nullhomotopy} we have a nullhomotopy of $\eu{L}:\bsu\to\pic(\Eor)$. Now $\eu{L}$ is the composite of the $J$-homomorphism and the tensor product with $V_{\U(1)}-\C$. If one passes from $\pic(\Eor)=\pic(\mrm{Perf}(\Eor))$ to $\pic$ of a Verdier quotient of $\mrm{Perf}(\Eor)$ where (the image of) $V_{\U(1)}-\C\simeq-\C$, then the nullhomotopy of $\eu{L}$ becomes a nullhomotopy of the $J$ homomorphism, supplying the $\Einf$ ring map from $\mrm{MSU}$ (cf. \cite[Construction 2.4]{CarmeliLueckeT2}). Passage to $\pic(\Eor\setminus\{e\})$ is such a quotient, since the image of $V_{\U(1)}$ in $\mrm{Perf}(\Eor)$ is $\eu{O}(e)$.

\end{rem}

\begin{rem}
    Let $U:= \Eor \setminus\{e\}$. From the fact that $\Theta_{\U(1)} = \Sigma^{-2}\eu{O}_{\Eor}(e)$ is 1-strict, one immediately deduces that $\Sigma^{-2}\eu{O}_U \simeq \Sigma^{-2}\eu{O}_{\Eor}(e)|_{U}$ is 1-strict and hence $\Sigma^{-4}\eu{O}_U$ is strict, which explains why the right-hand side of \eqref{eq:jacobi} is an $\Einf$-ring spectrum. Nevertheless, $\Sigma\eu{O}_U$ is 3-strict but not 2-strict. To see this, pass to the neighborhood of a supersingular curve over $L=\bar{L}$ of characteristic 2, and note that any nonzero 3-torsion point provides a section.
\end{rem}


\subsection{Consequences for line bundles on $\eu{M}_{\U(n)}$ and $\eu{M}_{T^n}$}

In this section we discuss some consequences of \Cref{thm:main_1_strict_theta}. Denote by 
$
    i : \Eor = \eu{M}_{\U(1)} \longrightarrow \eu{M}_{\U(n)}
$
the map induced from the inclusion 
\[
    \U(1) \hookrightarrow \U(n), \qquad z \mapsto \begin{pmatrix}
        z \\ & I_{n-1} 
\end{pmatrix}
\]
\begin{prop}\label[prop]{prop:str_un}
Given a line bundle $\eu{L} \in \Pic(\eu{M}_{\U(n)})$ we have 
    \begin{equation}\label{eq:str_Un}
        \str(\eu{L}) = \str(i^*\eu{L})
    \end{equation}
\end{prop}
\begin{proof}
For $n=1$ the map $i$ is the identity. For $n\geq2$, Meier's splitting \cite{MeierDuals} gives an equivalence of connective spectra
\begin{equation}\label{eq:pic_un}
    \pic(\eu{M}_{\U(n)})\simeq \Z\oplus\pic(\Eor)
\end{equation}
whose second projection is $i^*$. Every class in the first summand is 0-strict, so a class in the direct sum admits a $k$-strict lift precisely when its second component does, for every $k\geq0$.
\end{proof}
Recall from \cite{gukov2025new, MeierDuals} that there is a map from $\mrm{Bil}(\Z^n)$, symmetric bilinear forms on $\Z^n$, to $\pi_0\mrm{pic}(\eu{M}_{T^n})$. Furthermore, the group $\mrm{Bil}(\Z^n) \cong [BT^n, \ko[1,4]]$ fits into
\[
    0 \longrightarrow H^4(BT^n; \Z) \longrightarrow \mrm{Bil}(\Z^n) \longrightarrow H^2(BT^n; \Z/2) \longrightarrow 0.
\]
Write $B = (b_{ij}) \in \mrm{Bil}(\Z^n)$ as a symmetric $n\times n$ matrix with integral coefficients. We say that $B$ is \emph{odd} if its image in $H^2(BT^n; \Z/2)$ is nontrivial, and \emph{even} otherwise. Thus $B$ is even precisely when all its diagonal entries $b_{ii}$ are even. Let
\[
    p_i:(\Eor)^{\times n}\longrightarrow \Eor,\qquad
    p_{ij}:(\Eor)^{\times n}\longrightarrow(\Eor)^{\times2}
\]
be the projections to the $i$th factor and to the pair of factors indexed by $i$ and $j$, respectively. Set
\[
    H := \begin{pmatrix}
        0 & 1 \\
        1 & 0
    \end{pmatrix}.
\]

The line bundle $\eu{P} := \eu{L}_H$ associated to $H$ is the \emph{spectral Poincar\'e line bundle}. Explicitly,
\[
    \eu{P} 
    \simeq 
    m^*\Theta_{\U(1)}
       \otimes(p_1^*\Theta_{\U(1)})^{-1}
       \otimes(p_2^*\Theta_{\U(1)})^{-1}.
\]According to \cite{gukov2025new} we have $\eu{L}_{(1)} \simeq \Theta_{\U(1)}$ and 
    \[
        \eu{L}_{B+C} \simeq \eu{L}_B \otimes \eu{L}_C,
        \qquad 
        A^* \eu{L}_{B} \simeq \eu{L}_{A^TBA}
    \]
    where $A$ is an integral $(n\times m)$-matrix inducing a map $(\E)^{\times m}\to (\E)^{\times n}$. Decomposing $B = (b_{ij})$ into the diagonal and off-diagonal parts, we get

\begin{equation}
    \label{eq:decomp}
    \eu{L}_B \simeq 
    \left(
    \bigotimes_{i}
        p_i^*\Theta_{\U(1)}^{\otimes b_{ii}}
    \right)
    \otimes
    \left(
    \bigotimes_{i<j}
        p_{ij}^*\eu{P}^{\otimes b_{ij}}
    \right).
\end{equation}

\begin{lem}\label[lem]{lem:strpoincare}
    The line bundle $\eu{P}$ on $(\Eor)^{\times 2}$ admits a 0-strict structure.
\end{lem}
\begin{proof}
Let $x$ and $y$ be the coordinate characters of $T^2$. The formula above identifies $\eu{P}$ with the Thom line of $xy-x-y+1 \in \mrm{RU}(T^2)$. This virtual representation is the restriction of $\det-V_{\U(2)}+1 \in \mrm{RU(\U(2))}$ along $T^2\hookrightarrow\U(2)$. This means $\eu{P}$ is pulled back from a line bundle $\widetilde{\eu{P}}$ on $\eu{M}_{\U(2)}$.

Now we apply \Cref{prop:str_un}. Under the pullback $\U(1)\hookrightarrow \U(2)$, the virtual representation $\det-V_{\U(2)}+1$ becomes $x-x-1+1=0$, so the restriction of $\widetilde{\eu{P}}$ to $\Eor$ is trivial, which means $\widetilde{\eu{P}}$ and therefore $\eu{P}$ admits a 0-strict structure.
\end{proof}

\begin{thm}\label[thm]{thm:strictness}
    The line bundle $\eu{L}_B \in \mrm{Pic}(\eu{M}_{T^n})$ associated to the bilinear form $B \in \mrm{Bil}(\Z^n)$ has minimal strictness given by
    \begin{equation}\label{eq:str_Tn}
        \str(\eu{L}_B)
        =
        \begin{cases}
            0, & \text{ $B$ even},\\
            1, & \text{ $B$ odd}. 
        \end{cases}
    \end{equation}
\end{thm}
\begin{proof}
    By the decomposition (\ref{eq:decomp}) and \Cref{lem:strpoincare} that $\eu{P}$ is 0-strict, it suffices to treat the part $p_i^*\Theta_{\U(1)}^{\otimes b_{ii}}$. Note that this is 0-strict if all $b_{ii}$ are even. Conversely, if any $b_{ii}$ is odd, one may pull back along the inclusion of the $i$th factor $\eu{E}\hookrightarrow \eu{E}^{\times n}$ to see that $\eu{L}_B$ is not 0-strict. We see that $\eu{L}_B$ is 0-strict if and only if all $b_{ii}$ are even, and is 1-strict otherwise. On the other hand, note that the map
    \[
        \mrm{Bil}(\Z^n) \longrightarrow H^2(BT^n;\Z/2) \cong (\Z/2)^{\times n} 
    \]
    is precisely given by $B \mapsto (b_{11}, b_{22}, \dots, b_{nn}) \mod 2$. This proves \eqref{eq:str_Tn}.
\end{proof}


\begin{rem}
    In particular, both ${\det}^*\Theta_{\U(1)}$ and
    $\Theta_{\U(n)}$ have minimal strictness $1$.
    Moreover, the quotient ${\det}^*\Theta_{\U(1)}\otimes\Theta_{\U(n)}^{-1}$ is strict by
    \Cref{prop:str_un}, since they have
    the same restriction to $\U(1)$. It follows that for any compact Lie group $G$, the strictness of the Thom line $\eu{L}_V$ on $\eu{M}_G$ associated to $V\in\mrm{RU}(G)$ depends only on its rank and determinant by pullback along $\eu{M}_G \to \eu{M}_{\U(n)}$. For a connected compact Lie group $G$ and a virtual complex representation $V$ of virtual rank zero, $\eu{L}_V$ is strict precisely when $\det V$ is the square of a character of $G$. Otherwise $\str(\eu{L}_V) = 1$.
\end{rem}

\begin{rem}
    We conjecture that, for a general oriented spectral elliptic curve $\eu{E}$, the line bundle $\eu{L}_B$ is 0-strict after restriction to $\eu{E}^{\times n}$ precisely when $B$ is even or 2 is invertible on the base of $\eu{E}$.
\end{rem}

\subsection{The strictness of $\Theta_G$ and level--rank duality}

The examples above suggest a relationship between the partial strictness of line bundles on $\eu{M}_G$, block sum operations on compact Lie groups, and level--rank duality. In this section, we present a conjectural picture generalizing the previous analysis to the real case $G=\O(n)$, relating these different aspects, and provide justification subject to the equivariant String orientation.

\subsubsection{Block sums} Write $\mathbf{B}G$ for the orbit of a compact Lie group $G$ in orbispaces \cite{gepner2023equivariant}. Direct sum of inner product spaces gives commutative monoid objects
\[
 \coprod_{n\geq0}\mathbf{B}\O(n),\qquad
 \coprod_{n\geq0}\mathbf{B}\U(n),\qquad
 \coprod_{n\geq0}\mathbf{B}\Sp(n)
\]
in orbispaces. Here the three families arise from real, complex, and quaternionic inner product spaces, respectively. Nevertheless, note that 
\[
    \coprod_{n\geq 0} \mathbf{B}\SO(n)
\]
does not form a commutative monoid object in orbispaces. Indeed, we can regard the above as coming from the category of finite-dimensional real vector spaces $V$ with a volume form $\omega_V$ and volume-preserving morphisms. The braiding map $\beta: \R^n\oplus \R^m \cong \R^m\oplus \R^n$  induces
\[
    \beta^*\omega_{\R^m\oplus \R^n} = (-1)^{nm}\omega_{\R^n\oplus\R^m},
\]
so it does not preserve the volume form unless $nm$ is even. Thus the category is not symmetric monoidal. The same applies to $\coprod_{n\geq 0}\mathbf{B}\Spin(n)$ and $\coprod_{n\geq 0} \mathbf{B}\SU(n)$.

\subsubsection{A conjectural picture}

We will be concerned with the following families of compact Lie groups $G(n)$:
\[
    G(n) \in \{\O(n), \, \SO(n),\, \Spin(n), \,\U(n),\, \SU(n),\, \Sp(n)\}.
\]
Let $\Theta_{G(n)}$ denote the equivariant elliptic Thom line associated to the negative of the rank-zero virtual defining representation:
\[
    \Theta_{G(n)}:=\eu{E}ll_{G(n)}^\bullet\bigl(S^{-(V_{G(n)}-d_{G(n)})}\bigr),
 \qquad d_{G(n)}=\dim_\R(V_{G(n)}).
\]
For the spin group, $V_{G(n)}$ denotes the pullback of the standard orthogonal representation. When $G(n)=\U(1)$, this recovers the line bundle $\Theta_{\U(1)}$. We propose the following conjecture.

\begin{conjecture}\label[conjecture]{conj:thomlines}
The normalized $\Theta$-lines and block sum families admit partial strict structures with the following bounds:
\[
\begin{array}{c|ccc|cc|c}\label{table:str_conj}
     G(n)&\O(n)&\SO(n)&\Spin(n)&\U(n)&\SU(n)&\Sp(n)\\ \hline
     \text{strictness of }\Theta_{G(n)} & 2 & 1 & 0 & 1 & 0 & 0\\
     \text{strictness of $\coprod_{n} \mathbf{B}G(n)$}&0&1&2&0&1&0
    \end{array}
\]
\end{conjecture}

Here, by $k$-strictness of $\coprod_n \mathbf{B}G(n)$ we mean that there is a lax symmetric monoidal functor
\begin{equation}
    \Omega^\infty \S[0,k] \longrightarrow \mrm{OrbSpc}
\end{equation}
sending $n$ to $\mathbf{B}G(n)$ if $n\geq 0$ and $\varnothing$ otherwise. Note that the pattern of strictness between the line bundle side and the orbispace side in \Cref{conj:thomlines} is exactly that of level--rank duality \cite{lin2024topological}.

We have proved the 1-strictness of $\Theta_{\U(n)}$, and the 0-strictness of $\Theta_{\SU(n)}$ follows from \Cref{thm:pic} of Meier. We next give a general proof conditional on the equivariant String orientation.

\begin{assumption}[$G$-equivariant String orientation]
\label[assumption]{assumption:stringor}
Let $\ko^G$ denote the $G$-equivariant $\ko$-spectrum whose $\pi_0$ is $\mrm{RO}(G)$. The equivariant elliptic $J$-homomorphism admits a canonical factorization
    \begin{equation}\label{eq:stringor}
        \begin{tikzcd}
            \ko^{G} \arrow[r]\arrow[d]
                & {\pic}(\eu{M}_G) \\
            \ko[0,4]^{BG} \arrow[ru, dashed]
        \end{tikzcd}
    \end{equation}
\end{assumption}

\begin{prop}
    Under Assumption \ref{assumption:stringor}, the claim about the strictness of $\Theta_G$ is true.
\end{prop}
\begin{proof}
Note that the endomorphism spectrum of $\ko[a,4]$ is $\max\{0,3-a\}$-truncated, so $\ko[a,4]^{BG}$ admits a canonical $\S[0,\max\{0, 3-a\}]$-module structure. For the above list of groups, the reduced defining representation $d_G-V_G$ always factors through $\ko[a_G,4]^{BG}$, where
\[
    a_{\O(n)} = 1, \quad a_{\SO(n)} = a_{\U(n)}  = 
    2, \quad a_{\Spin(n)} = a_{\SU(n)} = a_{\Sp(n)} = 4.
\]
This proves the claimed upper bounds. We next consider the lower bounds. 

For $\SO(n)$ with $n\geq2$, restriction of the associated bundle along $\SO(2) \cong \U(1) \hookrightarrow\SO(n)$ recovers $\Theta_{\U(1)}$ and hence $\Theta_{\SO(n)}$ cannot be 0-strict.

For $\O(n)$ with $n\geq1$, restrict $V_{\O(n)}$ along some reflection $C_2\hookrightarrow\O(n)$ and then to the bottom $S^1$ of $BC_2$. The resulting family of invertible \(\mathrm{TMF}\)-modules has fiber \(\mathrm{TMF}\) and monodromy \(-1\), since a reflection has degree \(-1\) on the representation sphere. Thus, under the canonical splitting
\[
    \mathrm{pic}(\mathrm{TMF})^{S^1}
    \simeq \mathrm{pic}(\mathrm{TMF})
    \oplus\Omega\mathrm{pic}(\mathrm{TMF}),
\]
projection to the reduced summand gives $-1\in\pi_0\gl_1(\TMF)$, the degree of the reflection. If $\Theta_{\O(n)}$ were $1$-strict, then so would be this unit. For any $1$-strict element $x$ of a spectrum $X$, the element $\eta x$ admits a strict lift, since the composite $\Sigma\S\xrightarrow{\eta}\S\to\S[0,1]$ factors through
\[
    \Sigma\S\longrightarrow\Sigma\Z
       \longrightarrow\Sigma(\Z/2)\simeq\S[1,1]\longrightarrow\S[0,1].
\]
But $\eta(-1)=\eta\in\pi_1\gl_1(\TMF)$. Indeed, the $\TMF$-linear $J$-homomorphism sends $\eta\in\pi_1\ko$ to $-1$ and $\eta^2\in\pi_2\ko$ to the Hopf class in $\pi_2\pic(\TMF)$. This contradicts \Cref{prop:eta-nonstrict} and proves the remaining lower bound.\end{proof}

\begin{rem}
    On the physics side, interpreting $\Theta_G^{\otimes k}$ as an avatar of the classical \emph{spin} Chern--Simons theory for $G$ at level $k$, the 0-strictness of the line bundle corresponds to the descendability of such theories to \emph{oriented} manifolds.
\end{rem}

\section{Further directions}

In this section we list some topics which may warrant further study.

\subsection{Picard elements with structure}

We have focused on Picard elements $L:\S\to \pic(X)$ with the extra structure of a factorization of $L$ through the truncation map $\S\to\S[0,n]$. One can define this much more generally---for a pointed spectrum $u:\S\to A$, one defines a $A$-structure on $L$ to be a factorization of $L$ through $u$. One example that may be of interest is the pointed spectrum $1:\S\to \ku$. The $J$-homomorphism provides a $\ku$-structure on the class $\Sigma^2R\in\pic(R)$ for any $\Einf$-ring $R$, and the Thom spectrum of a Picard element with $\ku$-structure is closely related to the theory of cyclotomic bases (cf. \cite{CarmeliLueckeT2}).

\subsection{The geometry of $n$-strictness}
In this section we initiate the discussion of geometric interpretation of $n$-strictness.
By the Barratt--Priddy--Quillen theorem, the free $\Einf$-monoid on one generator, $\mathrm{FinSet}^{\simeq}\simeq\coprod_{r\geq0} B\Sigma_r$, has group completion $\Omega^\infty\S$. Hence $\Omega^\infty\S[0,n]$ is the free Picard $n$-groupoid on one object. An $n$-strict structure on an invertible object $L$ of $\eu C$ is a symmetric monoidal factorization
\[
    \mathrm{FinSet}^{\simeq}\longrightarrow\Omega^\infty\S[0,n]
    \longrightarrow\Omega^\infty\pic(\eu C)
\]
of $I\mapsto L^{\otimes I}$.  Since $\mathrm{FinSet}^{\simeq}$ is $1$-truncated, $\Omega^\infty\S[0,n]$ is \emph{not} the group completion of its $n$-truncation: one must first apply the \emph{$+$-construction}. In fact for any  $\mathbb{E}_\infty$-monoid $M$ and every $n \geq 0$, there is a canonical equivalence
\begin{equation}{\label{eq:group}}
    (\tau_{\leq n}(M^+))^{\mrm{gp}}
    \simeq
    \tau_{\leq n}(M^{\mrm{gp}}).
\end{equation}
By \cite[Corollary 7 and Theorem 9]{NikolausGroupCompletion}, we have $(M^+)_\infty\simeq M^{\mathrm{gp}}$. Since $\tau_{\leq n}(M^+)$ has hypoabelian fundamental group and Postnikov truncation commutes with filtered colimits, the canonical comparison map induces an equivalence
\[
\begin{aligned}
    \bigl(\tau_{\leq n}(M^+)\bigr)^{\mrm{gp}}
        &\simeq \bigl(\tau_{\leq n}(M^+)\bigr)_\infty\\
        &\simeq \tau_{\leq n}\bigl((M^+)_\infty\bigr)\\
        &\simeq \tau_{\leq n}(M^{\mrm{gp}}).
\end{aligned}
\]
In particular, by the Barratt--Priddy--Quillen theorem, taking $M=\mathrm{FinSet}^{\simeq}$ in \eqref{eq:group} yields
\[
    \bigl(\tau_{\leq n}((\mathrm{FinSet}^{\simeq})^+)\bigr)
    ^{\mathrm{gp}}
    \simeq \Omega^\infty\mathbb S[0,n].
\]
Note that a map $\mrm{FinSet}^\simeq \to \S \to X$ factors through $\S[0,n]$ if and only if it factors through $\tau_{\leq n}(\mrm{FinSet}^\simeq)^+$, and the latter serves as a convenient geometric model for this.

\emph{Level $0$.} $\Omega^\infty\S[0,0]\simeq\Z$ records cardinality: a $0$-strict structure coherently trivializes all permutation actions on
the powers $L^{\otimes r}$.

\emph{Level $1$.} $\Omega^\infty\S[0,1]$ has a 1-categorical model with objects $\Z$, automorphisms $\{\pm 1\}$ and symmetry $\beta_{p,q}=(-1)^{pq}$. The functor from $\mathrm{FinSet}^{\simeq}$ sends a permutation to its sign. Thus a $1$-strict structure is a coherent form of the Koszul sign rule: $\Sigma_r$ acts on $L^{\otimes r}$ through $\mrm{sgn}: \Sigma_r \to \Sigma_2$ and $A_r$ acts trivially.

\emph{Level $2$.} For $r\geq5$, $BA_r^+\to B\Sigma_r^+\to BC_2$ is a fiber sequence, so $\pi_2B\Sigma_r^+\cong H_2(BA_r;\Z)$, the \emph{Schur multiplier}. Stably it maps to $\pi_2\S=\Z/2\{\eta^2\}$, with class $w_2(\rho_r)\in H^2(BA_r;\mathbb F_2)$ classifying the spin double cover $\widetilde A_r\to A_r$, cf.\ the categorical sign character of \cite{ganter2008representation}. Hence a $2$-strict structure trivializes the $A_r$-action on $L^{\otimes r}$ after pullback to $\widetilde A_r$.

Given an $n$-strict class $g_L : \S[0,n] \longrightarrow \pic(R)$, we will discuss how to get $\Einf$-ring. The first approach is to take a Thom spectrum $\mrm{Th}(g_L)$. When $n=0$ this gives the usual graded $\Einf$-ring $\bigoplus_r L^{\otimes r}$. When $n=1$ this off by a $C_2$-quotient.

\setcounter{thm}{0}
\begin{prop}\label[prop]{previous:E_infty_from_super_strict}
    If $L\in \pi_0\pic(R)$ admits a 1-strict structure $g_L: \S[0,1] \to \pic(R)$, then $\bigoplus_r L^{\otimes r}$ admits an $\Einf$-structure after taking orbits for a $\Sigma_2$-action (in $\bigoplus_r L^{\otimes r}$-modules) determined by the connected cover of $\Omega^\infty g_L$, a map $B\Sigma_2\to \Pic(R)$. In particular, on homotopy groups the generator of $\Sigma_2$ acts by the element $g_L(\eta)\in\pi_0\mu_2(R)$.
\end{prop}
\begin{proof}
   To identify the underlying spectrum of $\mrm{Th}(g_L)$, it suffices to analyze the underlying map of spaces
    \[\Omega^\infty g_L: \Z\times B\Sigma_2\longrightarrow \Pic(R).\]
    $\mrm{Th}(g_L)$ can thus be written as an iterated Thom spectrum by first taking the Thom spectrum over $\Z$ to obtain a map $B\Sigma_2\to\Pic(\bigoplus_r L^{\otimes r})$. This is precisely a $\Sigma_2$-action on $\bigoplus_r L^{\otimes r}$ via $\bigoplus_r L^{\otimes r}$-module maps. To identify it, we proceed as follows. Since the action is by $\bigoplus_r L^{\otimes r}$-module maps, it suffices to determine the action on the unit summand $R\subset \bigoplus_r L^{\otimes r}$. But this summand corresponds to $\{0\}\times B\Sigma_2$, where the relative Thom construction is simply the connected cover construction, which finishes the proof.
\end{proof}

Alternatively, instead of modifying the homogeneous
components by taking a quotient, one may absorb the braiding of $L$ into the ambient symmetric monoidal structure following \cite{KeidarRagimov}. This yields higher analogues of the Koszul sign rule for graded rings. Let $\eu{C}$ be stable and presentably symmetric monoidal. The \emph{braiding} of $L\in \Pic(\mathcal C)$ is

\[
\psi_L\colon\tau_{\geq1}\S\to\S\xrightarrow{[L]}\pic(\mathcal C).
\]

By \cite[Theorem~2.2.9, Corollary~4.1.3]{KeidarRagimov}, maps $\tau_{\geq1}\S\to\pic(\eu C)$ classify symmetric monoidal refinements of Day convolution on $\mrm{Gr}_\Z\mathcal C=\mrm{Fun}(\Z,\eu C)$. Let $\mrm{Gr}_\Z^{-\psi_L}\eu C$ be the one classified by $-\psi_L$, explicitly defined by the colimit of
\[
    \Z \longrightarrow 
    \Sigma\tau_{\geq 1}\S
    \xrightarrow{-\Sigma\psi_L}
    \Sigma\pic(R)
    \longrightarrow 
    \mrm{br}(R).
\]

\begin{cor}\label[cor]{cor:twisted-graded}
$(X_r)\mapsto(L^{\otimes r}\otimes X_r)$ is a symmetric monoidal
equivalence
$\mrm{Gr}_\Z\eu C\simeq
 \mrm{Gr}_\Z^{-\psi_L}\eu C$.

In particular, $\bigoplus_r L^{\otimes r}$ is a commutative algebra in
$\mrm{Gr}_\Z^{-\psi_L}\eu C$.

\end{cor}

\begin{proof}

Transport the symmetric monoidal structure along this
$\mathbb E_1$-monoidal autoequivalence. The unit in degree one then
corresponds to $L^{-1}$, with braiding $-\psi_L$. Conclude by
\cite[Proposition~4.1.8]{KeidarRagimov}.

\end{proof}

Write $\alpha_L = \eta[L]$ for its self-braiding. On the homotopy category, the twisted symmetry of $\mrm{Gr}_\Z^{-\psi_L}\eu{C}$ is
    \begin{equation}\label{eq:koszul}
        \beta^{-\psi_L}_{X_p,Y_q}=\alpha_L^{pq}\beta_{X_p,Y_q}
    \end{equation}
    where $X_p$ is in degree $p$ and $Y_q$ is in degree $q$, while the $\infty$-category $\mrm{Gr}_\Z^{-\psi_L}\eu{C}$ itself records higher coherences.
\begin{rem}
    The construction of the twisted graded category itself does not require finite strictness. Rather, an $n$-strict structure exhibits the twisting braiding as one which factors through $\mathbb S[1,n]$. While its binary symmetry is already determined by $\alpha_L$, its higher coherence is governed by this Postnikov factorization. In this sense, the strictness filtration provides a hierarchy of homotopy-coherent generalizations of the Koszul sign rule.
\end{rem}

\begin{example}
    Let $R \in \mrm{CAlg}^\heartsuit$ be a classical commutative ring. We know that $[\Sigma R] \in \pi_0\pic(R)$ does not admit a strict structure unless $2=0$ in $R$. In particular, the $\mathbb{E}_1$-ring $\bigoplus_{k} \Sigma^k R$ does not admit an $\Einf$-$R$-algebra structure (or even an $\mathbb{E}_2$-structure), since homotopy commutativity would force the degree-one generator $x$ to satisfy $2x^2=0$. But by the above, 
    \[
        A_R:=\left(\bigoplus_k \Sigma^k R\right)_{h\Sigma_2}
        \in \mrm{Mod}_R
    \]
    admits a canonical $\Einf$-$R$-algebra structure. In fact, $R$ is $\MSO$-oriented and this ring is simply $\mrm{MOP}\otimes_{\MSO} R$, and in particular it admits a canonical $\mrm{MOP}$-orientation.

    On the other hand taking $\eu{C} = \mrm{Mod}_R$ and construct $\mrm{Gr}_\Z^{-\psi_{\Sigma R}}\mrm{Mod}_R$. According to \eqref{eq:koszul} the homotopy groups of a commutative algebra
$A$ in this twisted graded category satisfy
\[
    xy=(-1)^{ab+mn}yx,
    \qquad x\in\pi_a A_m,\quad y\in\pi_b A_n
\]
which precisely is the Koszul sign rule.
\end{example}

\IfFileExists{halpha.bst}{\bibliographystyle{halpha}}{\bibliographystyle{alpha}}

\bibliography{references}

\end{document}